\documentclass[11pt]{article}
\usepackage[T1]{fontenc}
\usepackage{lmodern,amsmath,amssymb,amsthm,mathtools,booktabs,longtable}
\usepackage{tikz}
\usepackage{float}
\usetikzlibrary{arrows.meta,positioning,calc}
\usepackage[margin=25mm]{geometry}
\usepackage[colorlinks=true,linkcolor=blue,citecolor=blue,urlcolor=blue]{hyperref}
\usepackage{microtype}
\hypersetup{pdftitle={On the Fibered Rational Maps: The Totally Degenerated Case - Kleinization and Bers Boundary Groups},pdfauthor={Peter Makienko}}
\makeatletter
\renewcommand*\l@subsection{\@dottedtocline{2}{1.5em}{3.2em}}
\makeatother
\newtheorem{theorem}{Theorem}[section]
\newtheorem{lemma}[theorem]{Lemma}
\newtheorem{proposition}[theorem]{Proposition}
\newtheorem{corollary}[theorem]{Corollary}
\theoremstyle{definition}
\newtheorem{definition}[theorem]{Definition}
\newtheorem{question}[theorem]{Question}
\theoremstyle{remark}
\newtheorem{remark}[theorem]{Remark}
\newcommand{\PP}{\mathbb P^1}
\newcommand{\CC}{\mathbb C}
\newcommand{\DD}{\mathbb D}
\newcommand{\HH}{\mathbb H}
\newcommand{\Teich}{\mathcal T}

\newcommand{\JJ}{\mathcal J}
\newcommand{\FF}{\mathcal F}
\DeclareMathOperator{\Rat}{Rat}
\DeclareMathOperator{\Act}{Act}
\DeclareMathOperator{\Int}{int}
\title{On the Fibered Rational Maps:\\The Totally Degenerated Case}
\author{Peter Makienko}
\date{7 December 2026}
\begin{document}
\maketitle
\begin{abstract}
We study fixed-base holomorphic families of rational maps: the global Julia set and the geometry of components  of the global Fatou set over hyperbolic parameters. We first analyze the discrepancy between the closure of fiberwise Julia sets and their individual fibers, with an explicit treatment of parabolic enrichment. After removing critical grand orbits from suitable attracting basins, we use marked quotient surfaces to describe their deformation through Bers fiber-space uniformization, distinguishing dynamically realized paths from abstract Teichm\"uller geodesics and pinching curves from ending laminations.

For the marked punctured-torus model, Brjuno-weighted geodesic currents link continued-fraction arithmetic, Thurston intersection data, and the small divisors of formal linearization. Their limiting behavior gives a geometric distinction between the normalized quadratic Siegel and Cremer cases; it is not asserted to characterize local connectivity for general rational maps.

Finilly for the concrete real quadratic family, we study a foliated filled-Julia ball and a separate three-dimensional bundle of regular grand-orbit surfaces. The interior orbit bundle has punctured-torus fibers and the abstract topological type of a punctured-torus hyperbolic three-manifold. Quasi-Fuchsian simultaneous uniformization describes possible regular geometries, while pinching at $t=1/4$ leads to a candidate Bers cusp limit with a three-punctured-sphere normalized boundary component.
\end{abstract}

\section*{Introduction}
The two constructions studied here arise from fixed-base rational
families $\Phi(b,z)=(b,f_b(z))$. The first takes limits of Julia sets
as parameters vary. At parabolic parameters these limits can contain
ordinary Fatou points.
Our concrete quadratic cusp theorem makes this distinction explicit.
We record basic invariance and equilibrium-measure properties as
background, separating them from the parabolic analysis.

The second construction removes critical grand orbits from selected
Fatou basins, takes the resulting regular surface quotients, and
uniformizes their marked deformation families with Bers fiber spaces.
For an ordinary attracting cycle the quotient is a punctured torus.
Critical marking and the three local M\"obius conjugacy directions
are kept distinct from intrinsic surface moduli. A classifying path
can be restricted to an actual geodesic only if it is realized by
dynamical parameters. In general, its Kleinian limit requires an additional convergence
argument. For a once-punctured torus with one conformal end fixed,
Minsky's classification identifies the Thurston and Bers boundaries;
a pinched curve at a cusp is distinct from a filling ending lamination.

For the real quadratic cardioid ray there is a second quotient,
contracting the external-angle foliation of a filled-Julia disk
bundle instead of grand orbits. An explicit map identifies this
quotient with the three-ball and its boundary with a topological
mating, for the fixed interval $I=[1/8,1/4]$. The choice of a canonical hyperbolic realization remains separate from this topological result.

\section{The family and its global Julia set}
\subsection*{Fibered dynamics and the meaning of total degeneration}
Let $\pi:X\to B$ be a specified holomorphic fibration with Riemann-sphere fibers, locally trivialized as $B\times\mathbb P^1$. A \emph{fibered rational dynamical system over the identity} is a holomorphic fiber-preserving map $\Phi:X\to X$ satisfying
\[
\pi\circ\Phi=\pi,\qquad
\Phi(b,z)=(b,f_b(z)),\qquad \deg(f_b)=d\ge2.
\]
Thus the base point $b$ remains fixed under every iterate, whereas the only active dynamical coordinate is the one-dimensional rational fiber. Throughout this article, \emph{totally degenerated fibered dynamics} means precisely this fixed-base, one-dimensional active-fiber situation, relative to the chosen fibration. The adjective does \emph{not} signify a drop in algebraic degree, a singular degeneration of the fibers, or an arbitrary map of $\mathbb C^2$ without a specified invariant fibration.

More generally, fibered rational maps may have a moving base, $\Phi(b,z)=(g(b),f_b(z))$; our case is the specialization $g=\mathrm{id}_B$. When the base is still pointwise fixed but the active fiber has complex dimension $k\ge2$, we use the term \emph{partially degenerated} for that separate higher-dimensional setting. These conventions concern the splitting into passive and active coordinates and should not be confused with the deformation or pinching of quotient Riemann surfaces considered later.

Let $M$ be a complex manifold and let $f:M\times\PP\to\PP$ be a holomorphic family of rational maps of a fixed degree $d\ge2$. The associated skew product is
\[
\Phi(\lambda,z)=(\lambda,f_\lambda(z)).
\]
Write $X=M\times\PP$, and define
\begin{equation}\label{eq:bundles}
\JJ^*=\bigcup_{\lambda\in M}\{\lambda\}\times J(f_\lambda),\qquad
\JJ=\overline{\JJ^*}^{\,X},\qquad \FF=X\setminus\JJ.
\end{equation}
The closure uses the ordinary product topology. The dependence on $M$ is essential: restricting the permitted perturbations may shrink $\JJ$ and enlarge $\FF$.

For the full coefficient family we take
\[
M=\Rat_d=\mathbb P^{2d+1}\setminus\{\operatorname{Res}(P,Q)=0\}.
\]
The resultant hypersurface parametrizes pairs of homogeneous degree-$d$ forms with a common zero. It is not the indeterminacy locus in the product: the rational evaluation map on $\mathbb P^{2d+1}\times\PP$ is indeterminate precisely on
\[
\{([P:Q],[Z:W]):P(Z,W)=Q(Z,W)=0\}.
\]
We do not include this incidence set in the domain of $\Phi$. Degree loss and degenerations toward this divisor require a separate compactification theory.

Writing $\FF^*=\bigcup_{\lambda\in M}\{\lambda\}\times F(f_\lambda)$, we have $\FF=\operatorname{Int}_X\FF^*$ and $\partial_X\FF^*\subset\JJ$.

\begin{theorem}[Joint normality]\label{thm:normal}
The set $\FF$ is exactly the locus where the maps
\[
h_n(\lambda,z)=f_\lambda^n(z),\qquad n\ge0,
\]
form a locally normal family with values in $\PP$.
\end{theorem}
\begin{proof}
Take $(\lambda_0,z_0)\in\FF$ and a product neighborhood $V\times D\subset\FF$. Choose three distinct repelling periodic points of $f_{\lambda_0}$. Each persists as a holomorphic repelling periodic section $a_j(\lambda)$ on a smaller $V$: the implicit function theorem applies to $f_\lambda^{p_j}(a)-a$ because its derivative in $a$ at the chosen point is a multiplier minus one, hence nonzero. Shrink $V$ so that these sections remain distinct.

Every $h_n(\lambda,z)$ on $V\times D$ avoids $a_1(\lambda),a_2(\lambda),a_3(\lambda)$. Otherwise complete backward invariance of $J(f_\lambda)$ would imply $z\in J(f_\lambda)$, contradicting $V\times D\subset\FF$. Let $A_\lambda$ be the Mobius map sending the three sections to $0,1,\infty$. It depends holomorphically on $\lambda$. The maps $A_\lambda\circ h_n$ omit three fixed values, so Montel's theorem gives local normality. The same holds after composition with $A_\lambda^{-1}$. We use the classical several-variable form of Montel on coordinate polydisks.

Conversely, if $\{h_n\}$ is normal on a product neighborhood, its restriction to every parameter fiber is normal. That neighborhood lies in $\FF^*$ and therefore in $\Int\FF^*=\FF$.
\end{proof}

\begin{proposition}[Complete invariance]\label{prop:invariance}
Both global sets are completely invariant:
\[
\Phi^{-1}(\JJ)=\JJ=\Phi(\JJ),\qquad
\Phi^{-1}(\FF)=\FF=\Phi(\FF).
\]
\end{proposition}
\begin{proof}
The skew product is proper and surjective. Indeed, the parameter coordinate is fixed and the sphere is compact, and every fiber map is onto. It is also open: locally, a nonconstant holomorphic map in the vertical variable maps small disks onto neighborhoods of its value, and this property persists under small changes in parameter by Rouche's theorem.

Fiberwise invariance gives $\Phi^{-1}(\JJ^*)=\JJ^*=\Phi(\JJ^*)$. Continuity implies $\Phi(\JJ)\subset\JJ$. If $\Phi(x)\in\JJ$, every open neighborhood $U$ of $x$ has open image meeting $\JJ^*$. Consequently $U$ meets $\Phi^{-1}(\JJ^*)=\JJ^*$, proving $x\in\JJ$. Surjectivity then gives equality of the images. Taking complements proves the statements for $\FF$.
\end{proof}

Restriction to a complex submanifold $N\subset M$ gives
\[
\JJ_N\subset\JJ_M\cap(N\times\PP),\qquad
\FF_M\cap(N\times\PP)\subset\FF_N.
\]
At a parameter where the fiber Julia sets vary Hausdorff continuously, the global Julia fiber equals the ordinary Julia set.

\begin{proposition}[Global Julia sets under open marked base change]\label{prop:completion-marked}
Let $\pi:\widetilde B\to B$ be an open continuous map and let the
pulled-back family be $\widetilde f_{\tilde b}=f_{\pi(\tilde b)}$.
Then, with the product topology used in \eqref{eq:bundles},
\begin{equation}\label{eq:global-base-change}
 \mathcal J_{\widetilde B}=(\pi\times\operatorname{id}_{\PP})^{-1}(\mathcal J_B).
\end{equation}
In particular, the identity holds across branch points of an open finite
critical-marking cover; such a cover does not introduce new global Julia points.
\end{proposition}
\begin{proof}
The fiberwise Julia locus of the pulled-back family is the inverse image
of the fiberwise Julia locus over $B$, and continuity gives one inclusion.
Conversely, take $(\tilde b,z)$ on the right. For any product
neighborhood $U\times W$ of $(\tilde b,z)$, the set $\pi(U)$ is an open
neighborhood of $\pi(\tilde b)$. The closure definition of $\mathcal J_B$
provides $b'\in\pi(U)$ and $z'\in W\cap J(f_{b'})$. Choosing
$\tilde b'\in U$ with $\pi(\tilde b')=b'$ gives a fiberwise Julia point
in $U\times W$. Hence $(\tilde b,z)\in\mathcal J_{\widetilde B}$.
\end{proof}

M\"obius conjugation is compatible with this construction:
$J(g\circ f_b\circ g^{-1})=g(J(f_b))$, so its fiberwise homeomorphism
$H(g,b,z)=(g,b,g(z))$ transports the global Julia and Fatou sets.

The present skew product fixes its base. This is a special case of the fibered rational maps studied by Jonsson \cite{JonssonFiber}, whose general form is $(x,z)\mapsto (g(x),Q_x(z))$ with a possibly moving compact base. The distinction matters when transferring theorems between the two settings.

\begin{proposition}[Continuous fiber equilibrium measures]\label{prop:jonsson-measures}
Let $K\subset M$ be compact and let $f_\lambda$ have constant degree $d\ge2$ on a neighborhood of $K$. There is a weakly continuous family of Borel probability measures $\mu_\lambda$ on $\PP$, $\lambda\in K$, such that
\[
 (f_\lambda)_*\mu_\lambda=\mu_\lambda,\qquad
 f_\lambda^*\mu_\lambda=d\mu_\lambda,\qquad
 \operatorname{supp}\mu_\lambda=J(f_\lambda).
\]
Each $\mu_\lambda$ is the unique measure of maximal entropy $\log d$ of $f_\lambda$; the skew product over $\operatorname{id}_K$ has topological entropy $\log d$. In particular $\lambda\mapsto J(f_\lambda)$ is lower semicontinuous: for $\lambda_j\to\lambda$ and $z\in J(f_\lambda)$ there exist $z_j\in J(f_{\lambda_j})$ with $z_j\to z$.
\end{proposition}
\begin{proof}
Restrict the family to the compact base $K$ and specialize Jonsson's fibered-map results to $g=\operatorname{id}_K$. The normalized fiber pullbacks of a smooth positive area form converge to $\mu_\lambda$; continuity and pullback relations follow from \cite[Theorem~2.1]{JonssonFiber}, the support identification from \cite[Proposition~2.4]{JonssonFiber}, and the entropy formula from \cite[Theorem~3.1]{JonssonFiber}. Uniqueness of maximal entropy on each fiber is classical (and also follows from the relative uniqueness statements in \cite[Section~6]{JonssonFiber}).

For lower semicontinuity, fix a neighborhood $D$ of $z$ and a continuous nonnegative test function $\varphi$ supported in $D$ with $\int\varphi\,d\mu_\lambda>0$. Weak continuity implies $\int\varphi\,d\mu_{\lambda_j}>0$ for large $j$, so $J(f_{\lambda_j})\cap D\ne\varnothing$. Taking shrinking disks around $z$ proves the claim.
\end{proof}
\begin{remark}[What the measure theorem does not say]\label{rem:jonsson-limits}
Weak continuity of $\mu_\lambda$ does \emph{not} imply upper semicontinuity of their supports. Thus it does not by itself imply that $\JJ^*$ is closed or that $\JJ=\JJ^*$. The closure in \eqref{eq:bundles} remains necessary at unstable parameters. Jonsson's related theorem for polynomial skew products on $\CC^2$ \cite[Proposition~3.2 and Corollary~6.5]{JonssonSkew} concerns a \emph{moving} polynomial base and its two-dimensional Julia set; it is a useful analogy but does not directly uniformize our parameter fibers.
\end{remark}

\begin{proposition}[Stable fibers have no additional Julia points]\label{prop:stable-graph}
Let $B\subset M$ be a parameter neighborhood admitting a continuous family of sphere homeomorphisms $h_b$, normalized by $h_{b_0}=\operatorname{id}$ and satisfying $h_b\circ f_{b_0}=f_b\circ h_b$. Then $J(f_b)=h_b(J(f_{b_0}))$ varies continuously in the Hausdorff topology on $B$. Consequently
\[
 \JJ\cap (B\times\PP)=\JJ^*\cap(B\times\PP),\qquad
 \FF\cap(B\times\PP)=\bigcup_{b\in B}\{b\}\times F(f_b).
\]
These identities are local in the stable parameter neighborhood and do not require global triviality of the parameter space.
\end{proposition}
\begin{proof}
A topological conjugacy of rational maps carries the classical Julia set to the classical Julia set (e.g., by the repelling-periodic-point or equicontinuity characterization). The map $(b,z)\mapsto h_b(z)$ is continuous, and the compact set $J(f_{b_0})$ has images varying continuously in the Hausdorff metric. Hence its graph over $B$ is relatively closed. For a sequence of points of $\JJ^*$ converging to a point over $b\in B$, the parameters eventually lie in $B$, so the limit belongs to $J(f_b)$. The reverse inclusion is immediate from the definition; complements give the second identity.
\end{proof}

\subsection{A global theorem: topology, measure, and line fields}\label{sec:global-synthesis}
For a rational map $f$ let $n_{\mathrm{LF}}(f)$ denote the number of
positive-area ergodic components in its Julia set supporting an invariant
measurable line field, equivalently the complex dimension of the space of
$f$-invariant Beltrami differentials supported on $J(f)$ (cf.~\cite{MS}).
The latter is a finite-dimensional vector space; the phrase ``number of
line fields'' is understood in this ergodic sense, not as a count of all
unit-modulus representatives.

\begin{theorem}[Global Julia-set synthesis]\label{thm:global-julia-synthesis}
Let $M$ be a connected complex parameter manifold of positive dimension,
$f:M\times\PP\to\PP$ a holomorphic family of rational maps of constant
degree $d\ge2$, and let $\Phi$, $\JJ$, and $\FF$ be defined by
\eqref{eq:bundles}. Then the following hold.
\begin{enumerate}
\item \textbf{Invariance and normality.}
The closed set $\JJ$ and its open complement $\FF$ are completely
$\Phi$-invariant. Moreover $\FF$ is exactly the joint-normality locus
of the iterates $f_\lambda^n(z)$.
\item \textbf{Equilibrium-measure description.}
Every fiber has a unique maximal-entropy probability $\mu_\lambda$,
with entropy $\log d$ and support $J(f_\lambda)$. These measures vary
weakly continuously with $\lambda$, and
\[
  \JJ=\overline{\bigcup_{\lambda\in M}
       \{\lambda\}\times\operatorname{supp}\mu_\lambda}^{\,M\times\PP}.
\]
On any open structurally stable parameter neighborhood admitting a
jointly continuous conjugacy, the closure adds no new points in the
fibers; the ordinary and global Julia fibers coincide there.
\item \textbf{Failure of exactness in the parameter direction.}
The restriction $\Phi|_\JJ$ is neither topologically transitive nor
topologically exact. If $K\subset M$ is compact and $\nu$ is a
non-Dirac Borel probability on $K$, then the fiber-equilibrium measure
\[
 \widehat\mu_\nu=\int_K\bigl(\delta_\lambda\otimes\mu_\lambda\bigr)
 \,d\nu(\lambda)
\]
is $\Phi$-invariant and supported on $\JJ$, but is not ergodic and
hence is not measure-theoretically exact. This does not contradict
topological exactness of individual rational maps on their ordinary
Julia sets.
\item \textbf{Positive ambient volume for the full family.}
For $M=\Rat_d$, the set
\[
 E_d=\{f\in\Rat_d:J(f)=\PP\}
\]
has positive Lebesgue measure in coefficient charts. Consequently there
exist relatively compact coordinate domains $V\Subset\Rat_d$ with
\[
  \operatorname{vol}_{V\times\PP}\bigl(\JJ\cap(V\times\PP)\bigr)>0.
\]
This assertion concerns the full coefficient family; it need not
hold for an arbitrary restricted analytic family and does not imply
$\operatorname{Int}(\JJ)\ne\varnothing$.
\item \textbf{Open stability components and line-field moduli.}
For every $f\in\Rat_d$,
\[
 0\le n_{\mathrm{LF}}(f)\le 2d-2.
\]
If $U\subset\Rat_d$ is a connected open family of quasiconformally
conjugate maps, then $n_{\mathrm{LF}}$ is constant on $U$. If one
(equivalently every) map in $U$ has a Julia set of positive spherical
area, then $\JJ\cap(U\times\PP)$ has positive product volume on every
nonempty relatively compact parameter subdomain of $U$.
In the especially strong \emph{conditional} situation where $U$ is
an open structurally stable component in the full coefficient space
and $J(f_0)=\PP$ for one $f_0\in U$, one has
\[
 J(f)=\PP,\qquad n_{\mathrm{LF}}(f)=2d-2
 \quad(f\in U),\qquad
 U\times\PP\subset\operatorname{Int}(\JJ).
\]
The theorem does \emph{not} assert the existence of such an open
component. The existence of nonhyperbolic stable components is a
central unresolved issue of rational dynamics.
\end{enumerate}
\end{theorem}

\begin{proof}
Part (1) is Theorem~\ref{thm:normal} and
Proposition~\ref{prop:invariance}. Part (2) follows from
Propositions~\ref{prop:jonsson-measures} and~\ref{prop:stable-graph};
weak continuity is local, hence follows by restricting to compact
parameter neighborhoods. The identity for the closure is simply the
support formula in the definition, and is \emph{not} an assertion of
upper semicontinuity of supports.

For part (3), choose disjoint nonempty parameter open sets $V_1,V_2$
with disjoint closures in $M$. Each fiber Julia set is nonempty, so
$W_i=\JJ\cap(V_i\times\PP)$ are nonempty relatively open subsets of
$\JJ$. Because $\pi_M\circ\Phi=\pi_M$, we have
$\Phi^n(W_1)\cap W_2=\varnothing$ for every $n\ge0$.
This rules out topological transitivity, hence topological exactness.
The probability $\widehat\mu_\nu$ is invariant by the invariance of
each $\mu_\lambda$. Its projection to $M$ is $\nu$; choosing a
measurable $A\subset K$ with $0<\nu(A)<1$, the set
$\pi_M^{-1}(A)$ is invariant modulo $\widehat\mu_\nu$ and has
measure strictly between zero and one. Thus the system is not ergodic,
and therefore not exact in the measure-theoretic sense.

For (4), Rees's positive-parameter-measure theorem
\cite[Theorem A and Corollary 1.4]{Rees} supplies a positive-Lebesgue-
measure subset of $\Rat_d$ consisting of maps ergodic for a finite
invariant measure equivalent to spherical area, with full-sphere Julia
sets. There is a relatively compact coefficient chart $V$ for which
$\operatorname{Leb}(E_d\cap V)>0$. By definition of $\JJ$,
$(E_d\cap V)\times\PP\subset\JJ$. Fubini's theorem gives the
asserted positive product volume.

For (5), the finite-dimensional invariant-Beltrami description and
the McMullen--Sullivan formula
\[
 \dim_{\CC}\Teich(\PP,f)
   =n_{\mathrm{AC}}(f)+n_{\mathrm{HR}}(f)
    +n_{\mathrm{LF}}(f)-n_{\mathrm{P}}(f)
\]
are established in \cite{MS}; see also the discussion of the
Julia-line-field factors there. The natural map from dynamical
Teichmuller space to the degree-$d$ moduli space bounds
$n_{\mathrm{LF}}(f)\le\dim_{\CC}\Teich(\PP,f)\le2d-2$.
A quasiconformal conjugacy preserves the measure class of spherical
area, intertwines the dynamics on the Julia sets, and transports
the ergodic line-field components; hence $n_{\mathrm{LF}}$ is constant
throughout the indicated conjugacy family. It also preserves
positivity of area. Joint Hausdorff continuity on $U$ follows from
Proposition~\ref{prop:stable-graph}, and Fubini yields the stated
product-volume conclusion.

Finally assume the additional full-sphere, structurally stable
hypothesis. Quasiconformal conjugacy gives $J(f)=\PP$ on $U$.
Structural stability in the \emph{full} parameter space means the
quasiconformal conjugacy locus has an open image in moduli;
therefore its dynamical Teichmuller space has the maximal possible
complex dimension $2d-2$ (finite Mobius isotropy does not change
dimension). Since the Fatou set is empty,
$n_{\mathrm{AC}}=n_{\mathrm{HR}}=n_{\mathrm{P}}=0$; the displayed
formula forces $n_{\mathrm{LF}}=2d-2$.
Finally $U\times\PP\subset\JJ$ because every ordinary Julia fiber
is the full sphere, and this product is open in the ambient space.
\end{proof}

\begin{remark}[Scope of the line-field conclusion]\label{rem:lf-scope}
A positive-volume set of parameters with $J(f)=\PP$, as supplied by
Rees, is not an open parameter component. In particular, one cannot
infer the existence of an open component with $2d-2$ line-field
factors by intersecting that positive-measure set with an open dense
stability locus. Nor does positive area of a Julia set itself imply
an invariant line field. The exceptional flexible Lattes examples
carry line fields on full-sphere Julia sets, but form special lower-
dimensional parameter loci rather than open components of the full
$\Rat_d$; see \cite{MS,MilnorLattes}.
\end{remark}

\section{Attracting basins and activity}\label{sec:attraction-activity}
The following persistence result identifies the part of the global Fatou
set that requires no hypothesis on critical orbits or parameter
transversality.

\begin{proposition}[Persistence of attracting basins]\label{prop:attraction}
Let $\mathcal A\subset M\times\PP$ consist of pairs $(b,z)$ for which
$z$ belongs to the basin of an attracting or superattracting cycle of
$f_b$. Then $\mathcal A$ is open and $\mathcal A\subset\FF$.
\end{proposition}
\begin{proof}
Fix a point $z_0$ attracted to a period-$p$ point $a_0$ of
$f_{b_0}$. Since $(f_{b_0}^{p})'(a_0)\ne1$, the implicit function
theorem continues the cycle holomorphically to $a(b)$ for $b$ near
$b_0$. In local coordinates a disk $D$ about $a_0$ may be chosen
so that $f_b^p(\overline D)\Subset D$ uniformly for $b$ in a smaller
neighborhood. Some iterate $f_{b_0}^N(z_0)$ lies in $D$, and the
same is true for all $(b,z)$ near $(b_0,z_0)$. The return iterates
then converge locally uniformly to $a(b)$; each of the other
residue classes modulo $p$ converges to the corresponding cycle
point. Thus the attracting basin is open in the product and the
iterates are jointly normal there. Theorem~\ref{thm:normal} gives
the inclusion in $\FF$.
\end{proof}

For a holomorphic section $s:B\to\PP$ define $\Act(s)$ as the
non-normality locus of the family of parameter maps
$b\mapsto f_b^n(s(b))$. Restriction of joint normality to the graph
of $s$ yields
\begin{equation}\label{eq:activity-global-julia}
 \{(b,s(b)): b\in\Act(s)\}\subset\JJ.
\end{equation}
If $s=c_j$ is a marked critical section, this statement connects
the global Julia set with critical activity; it does not assert that
such a point belongs to $\JJ\setminus\JJ^*$. Indeed, a critical
point on the ordinary Julia set already belongs to $\JJ^*$, whereas
critical points in attracting basins are passive by the proposition.
On a local critically marked cover the critical locus of the skew
product is the union of the critical graphs (with multiplicities).
DeMarco's support theorem for the bifurcation current
$T_{\mathrm{bif}}=dd^cL$ therefore implies
\[
 \operatorname{supp}(T_{\mathrm{bif}})
 \subset \operatorname{pr}_M\bigl(\JJ\cap
 \operatorname{Crit}(\Phi)\bigr).
\]
The inclusion is only about the projection of the active critical
graphs: it does not make an entire parameter fiber globally Julia.

\section{Limits of Julia sets and pullback through transit maps}
All set convergence below uses the spherical metric $\chi$ on $\PP$. For compact sets $K_n$, write
\[
\liminf K_n=\{z:\operatorname{dist}_\chi(z,K_n)\to0\},
\quad
\limsup K_n=\{z:\liminf_n\operatorname{dist}_\chi(z,K_n)=0\}.
\]
The first condition means that every neighborhood meets all sufficiently late sets; the second means that it meets infinitely many of them. A Hausdorff limit, when it exists, equals both. The space of nonempty compact subsets of $\PP$ is compact in the Hausdorff metric. The following is the reformulations of Douady theorem see .

\begin{proposition}[Semicontinuity bounds for polynomial limits]\label{prop:poly-limits}
For any coefficient-convergent sequence of polynomials $p_n\to p$
of fixed degree $d\ge2$ (with nonzero limiting leading coefficient),
\[
 J(p)\subset\liminf_{n\to\infty}J(p_n)
 \subset\limsup_{n\to\infty}J(p_n)
 \subset\limsup_{n\to\infty}K(p_n)\subset K(p).
\]
In general these inclusions cannot be upgraded to equality at a
parabolic parameter without additional perturbations.
\end{proposition}
\begin{proof}
A common escape radius exists for all large $n$. If $z\notin K(p)$,
some fixed iterate $p^N(z)$ lies strictly outside that radius;
by uniform convergence of the fixed iterates, a neighborhood of $z$
therefore misses $K(p_n)$ for all large $n$. This proves the final
inclusion. For the first inclusion, continue a repelling periodic point
of $p$ into nearby polynomials using the implicit function theorem,
and use the density of repelling periodic points in $J(p)$.
The intermediate inclusions are set-theoretic.
\end{proof}

\begin{remark}[Why the permitted parameter directions matter]\label{rem:conjugacy-not-enrichment}
For $p(z)=z+z^2$ and $h_t(z)=z+t$, the nonconstant family
$p_t=h_t\circ p\circ h_t^{-1}$ has
$J(p_t)=h_t(J(p))$ and $K(p_t)=h_t(K(p))$.
Both sets vary continuously, yet the global Julia fiber at $t=0$ is
just $J(p)$; its parabolic Fatou basin is not added. Hence the
phase-realization hypothesis of Theorem~\ref{thm:parabolic} is a
condition on the \emph{actual family}, not merely on its central map.
\end{remark}

\begin{lemma}[Pullback through a nonconstant iterate limit]\label{lem:transit}
Suppose $f_n\to f$ in $\Rat_d$, $N_n$ are positive integers, and
\[
f_n^{N_n}\longrightarrow g
\]
locally uniformly in the spherical metric on a domain $U$, where $g:U\to\PP$ is holomorphic and nonconstant. Then
\begin{equation}\label{eq:transit}
g^{-1}(J(f))\subset\liminf_n J(f_n).
\end{equation}
\end{lemma}
\begin{proof}
Fix $w\in U$ with $g(w)\in J(f)$, and any relatively compact neighborhood $W$ of $w$ in $U$. Since $g$ is open, $g(W)$ is a neighborhood of $g(w)$. Density of repelling periodic points in $J(f)$ supplies such a point $a\in g(W)$. Pick $v\in W$ with $g(v)=a$.

Choose a target coordinate $\eta$ near $a$ with $\eta(a)=0$, and a small disk $D\Subset W$ centered at $v$ such that $g(\overline D)$ stays in this coordinate chart and $\eta\circ g$ has no zero on $\partial D$. Its zero at $v$ has finite positive multiplicity; no noncriticality assumption is needed.

If $a$ has period $p$, the implicit function theorem gives a periodic point $a_n\to a$ of $f_n$, because the derivative of $f^p(z)-z$ at $a$ is nonzero. Its multiplier remains of modulus greater than one, so $a_n\in J(f_n)$. Local spherical convergence, on a compact set mapped into the chosen target chart, becomes uniform convergence in that coordinate. Hence
\[
\eta\bigl(f_n^{N_n}(z)\bigr)-\eta(a_n)
\longrightarrow \eta(g(z))
\]
uniformly on $\overline D$. Rouche's theorem gives a zero $v_n\in D$ for all sufficiently large $n$. Thus $f_n^{N_n}(v_n)=a_n$ and $v_n\in J(f_n)$ by backward invariance.

We have proved that every $W$ meets every sufficiently late $J(f_n)$, which is precisely \eqref{eq:transit}. Notice that the target $a$ may depend on $W$; a single nearby but unequal target need not have inverse images converging to $w$.
\end{proof}

\begin{lemma}[Finite pullback of approximating points]\label{lem:finite}
If $f_n\to f$ in $\Rat_d$, $z_n\in J(f_n)$, $z_n\to z$, and $f^k(w)=z$ for a fixed $k\ge0$, then there exist $w_n\in J(f_n)$ tending to $w$.
\end{lemma}
\begin{proof}
For $k=0$ there is nothing to prove. Otherwise, use local coordinates about $w$ and $z$. On a sufficiently small disk about $w$, the equation $f^k(\zeta)=z$ has an isolated zero at $w$, of some multiplicity $m\ge1$. Since $f_n^k\to f^k$, Rouche's theorem gives solutions of $f_n^k(\zeta)=z_n$ in every sufficiently small such disk for all large $n$. Selecting solutions in shrinking disks, by a diagonal choice, gives $w_n\to w$. Each $w_n$ belongs to $J(f_n)$ by complete invariance.
\end{proof}

\section{Fatou coordinates and the phase-selection theorem}
\subsection{The return map and its petals}
Fix $f_0=f_{\lambda_0}$. Suppose $a$ belongs to a parabolic cycle of period $r$ whose multiplier has exact order $q$. Set
\[
m=rq,\qquad F=f_0^m.
\]
Then $a$ is fixed by $F$ with multiplier one. In a coordinate centered at $a$,
\[
F(z)=z+bz^{\nu+1}+O(z^{\nu+2}),\qquad b\ne0,\ \nu\ge1.
\]
The integer $\nu$ may exceed one. Choose one attracting petal $P^-$ and an outgoing petal $P^+$. Classical Fatou coordinates \cite{Milnor,Douady} provide injective maps on suitably chosen petals satisfying Abel's equation. We normalize them by
\[
\phi^-\circ F=\phi^-+1,\qquad \phi^+\circ F=\phi^++1,
\]
where the second identity holds whenever both sides are defined. Their images contain a right and a left half-plane, respectively. We use petals adapted to these half-planes.

Define the incoming basin associated to $P^-$ by
\[
B^-:=\bigcup_{k\ge0}F^{-k}(P^-).
\]
It excludes points landing exactly on the parabolic cycle. Such points already lie in $J(f_0)$.

\begin{proposition}[Continuation of the coordinates]\label{prop:coordinates}
The incoming coordinate extends holomorphically to $B^-$ by
\begin{equation}\label{eq:incoming}
\phi(z)=\phi^-(F^k(z))-k\quad\text{if }F^k(z)\in P^-.
\end{equation}
The inverse outgoing coordinate extends to a nonconstant holomorphic map $\psi:\CC\to\PP$ satisfying
\begin{equation}\label{eq:outgoing}
\psi(\zeta+1)=F(\psi(\zeta)).
\end{equation}
Moreover, $\phi(B^-)=\CC$, and $\phi$ is nonconstant on every connected component of $B^-$.
\end{proposition}
\begin{proof}
If two integers in \eqref{eq:incoming} are admissible, Abel's equation on the forward invariant petal gives the same answer. These local formulas are holomorphic and agree on overlaps, giving the claimed extension. Locally they are compositions of a nonconstant iterate with an injective Fatou coordinate, minus a constant, so they are nonconstant.

Let $\psi_0=(\phi^+)^{-1}$ on a left half-plane $H^-$. For $\zeta\in\CC$, choose $k$ large enough that $\zeta-k\in H^-$, and set
\[
\psi(\zeta)=F^k\bigl(\psi_0(\zeta-k)\bigr).
\]
The inverse Abel relation shows independence of $k$; the local formulas glue to a holomorphic sphere-valued map. They agree with $\psi_0$ on $H^-$, so the extension is nonconstant and satisfies \eqref{eq:outgoing}.

Finally, given $t\in\CC$, choose $k$ such that $t+k\in\phi^-(P^-)$, and let $x\in P^-$ have that coordinate. Since $F$ is a surjective rational map, there is $z$ with $F^k(z)=x$. Such $z$ lies in $B^-$ and \eqref{eq:incoming} gives $\phi(z)=t$.
\end{proof}

\begin{definition}[Lavaurs maps and realization]\label{def:realization}
For $\sigma\in\CC$, set
\[
g_\sigma(z)=\psi\bigl(\phi(z)+\sigma\bigr),\qquad z\in B^-.
\]
We say that all phases for this incoming/outgoing pair are \emph{realizable in the family} if, for every $\sigma\in\CC$, there exist $\lambda_n\to\lambda_0$, $\lambda_n\ne\lambda_0$, and integers $N_n\to\infty$ such that
\begin{equation}\label{eq:realization}
f_{\lambda_n}^{mN_n}\longrightarrow g_\sigma
\quad\text{locally uniformly on }P^-.
\end{equation}
Only convergence on the incoming petal is required in this definition.
\end{definition}

\begin{proposition}[Commutation and nonconstancy]\label{prop:commutation}
On $B^-$,
\[
g_\sigma\circ F=F\circ g_\sigma=g_{\sigma+1}.
\]
Each $g_\sigma$ is holomorphic and nonconstant on every component. It need not be locally injective.
\end{proposition}
\begin{proof}
The first equality follows by substituting $\phi(F(z))=\phi(z)+1$; the second follows from \eqref{eq:outgoing}. Holomorphicity is preserved by composition. On each component the image of $\phi$ is open, so constancy of $\psi\circ T_\sigma\circ\phi$ would force $\psi$ to be constant by the identity theorem. Critical points may occur in either continued coordinate.
\end{proof}

\begin{theorem}[Parabolic enrichment by phase selection]\label{thm:parabolic}
Assume all phases for a chosen incoming/outgoing pair are realizable in the family. For every $w\in B^-$ there are parameters $\lambda_n(w)\to\lambda_0$ and points $w_n\in J(f_{\lambda_n(w)})$ such that $w_n\to w$. The sequence may be chosen so that
\[
w\in\liminf_n J(f_{\lambda_n(w)}).
\]
Consequently,
\begin{equation}\label{eq:global-parabolic}
\{\lambda_0\}\times B^-\subset\JJ.
\end{equation}
If the realization hypothesis holds for an outgoing choice for every incoming petal of the return map, the same conclusion holds for the entire parabolic basin of the original cycle, including its preperiodic Fatou components.
\end{theorem}
\begin{proof}
First suppose $w\in P^-$. The nonconstant meromorphic function $\psi:\CC\to\PP$ omits at most two values, by Picard's theorem. The rational map $f_0$ has infinitely many repelling periodic points. Therefore there is such a point $a\in\psi(\CC)$. Choose $\zeta_a$ with $\psi(\zeta_a)=a$ and define
\begin{equation}\label{eq:phase-choice}
\sigma(w)=\zeta_a-\phi(w).
\end{equation}
Then $g_{\sigma(w)}(w)=a\in J(f_0)$. Realize this phase as in \eqref{eq:realization}. The transit lemma, with iterate lengths $mN_n$, implies
$w\in\liminf J(f_{\lambda_n})$. Equivalently, distances from $w$ to these compact sets tend to zero; choosing nearest points gives $w_n\to w$.

Now let $w\in B^-$ and select $k$ so that $x=F^k(w)\in P^-$. Apply the first part to $x$, obtaining $x_n\in J(f_{\lambda_n})$, $x_n\to x$. Lemma~\ref{lem:finite}, with exponent $mk$, gives $w_n\in J(f_{\lambda_n})$ converging to $w$. This proves the liminf assertion and hence \eqref{eq:global-parabolic}.

Every Fatou point attracted to the original cycle eventually enters an attracting petal of $F$ at some point of that cycle. Petals at the other cycle points can be carried to those at $a$ by finitely many iterates of $f_0$. Apply the proved statement to the appropriate petal, and then Lemma~\ref{lem:finite} once more. This proves the final assertion. Points eventually equal to the cycle lie in the original Julia set and are already in $\JJ$.
\end{proof}

\begin{remark}[What is and is not assumed]
Theorem~\ref{thm:parabolic} separates the general pullback argument from the analytic realization theorem. In particular, passing to $F=f_0^{rq}$ does not permit arbitrary perturbations of $F$ in $\Rat_{d^{rq}}$: one must realize the transit by iterates of maps in the original family. A constant family has no such realization and its global Julia fiber is just $J(f_0)$. Multiple-petal cases require the appropriate unfolding theorem. Neither issue is removed by choosing a multiplier of modulus close to one.
\end{remark}

\section{The quadratic cusp: an unconditional application}
Let
\[
p_\varepsilon(z)=z^2+\frac14+\varepsilon,\qquad p=p_0.
\]
The point $1/2$ is a simple parabolic fixed point. Write $B$ for its full parabolic Fatou basin. For this map $B=\Int K(p)$ and $K(p)=\overline B$; these are standard properties of the parabolic quadratic cusp \cite{Milnor,Douady}. The incoming coordinate and outgoing parametrization will be normalized in the convention of the following theorem.

\paragraph{Classical input (Douady--Lavaurs).}
For each $\sigma\in\CC$, if $\varepsilon_n\to0$ with positive real part and a square-root branch is chosen so that
\begin{equation}\label{eq:lavaurs}
N_n-\frac{\pi}{\sqrt{\varepsilon_n}}\longrightarrow\sigma,
\end{equation}
then $p_{\varepsilon_n}^{N_n}\to g_\sigma$ locally uniformly on $B$. This is the classical parabolic transit theorem; the precise quadratic normalization is recorded in \cite[Proposition 2.3]{Jaksztas}.

\begin{theorem}[Explicit approximation at the cusp]\label{thm:cusp}
For each $w\in B$ one can choose a phase $\sigma(w)$ such that, for all sufficiently large integers $n$,
\begin{equation}\label{eq:explicit}
\varepsilon_n=\frac{\pi^2}{(n-\sigma(w))^2}
\end{equation}
satisfies
\[
w\in\liminf_{n\to\infty}J(p_{\varepsilon_n}).
\]
For the quadratic parameter family $p_c(z)=z^2+c$, its global Julia fiber at $c=1/4$ is
\begin{equation}\label{eq:cusp-fiber}
\JJ\cap\bigl(\{1/4\}\times\PP\bigr)
=\{1/4\}\times K(p).
\end{equation}
The same equality holds for the global Julia fiber of the full degree-two rational family at the map $p$.
\end{theorem}
\begin{proof}
Select an outgoing parameter $\zeta_a$ mapping to a repelling periodic point $a$ and put $\sigma(w)=\zeta_a-\phi(w)$, as in \eqref{eq:phase-choice}. For \eqref{eq:explicit}, take
$\sqrt{\varepsilon_n}=\pi/(n-\sigma(w))$. Then \eqref{eq:lavaurs} holds exactly with $N_n=n$; moreover $\operatorname{Re}\varepsilon_n>0$ for all large $n$. The classical theorem and Lemma~\ref{lem:transit} imply the claimed liminf inclusion. This argument works on all of $B$ because the cited quadratic convergence holds there.

Thus the global Julia fiber contains $B$, and also its closure $K(p)$, since $\JJ$ is closed. The complement of $K(p)$ in the sphere is the attracting basin of infinity. By persistence of attraction, none of those points lies in the global Julia fiber. This proves \eqref{eq:cusp-fiber}. In the full rational family the lower inclusion still holds because the polynomial perturbations are available, and the upper inclusion still follows from persistence of the superattracting cycle at infinity of the base map. Its continuation need not remain at infinity under arbitrary rational perturbations; persistence of the attracting cycle is all that is used.
\end{proof}

\begin{remark}[Choice of perturbation coordinate]
Formula \eqref{eq:explicit} uses the additive parameter of $z^2+1/4+\varepsilon$. It is not a formula for the multiplier parameter in $z\mapsto\lambda z+z^2$. Converting to that parametrization changes the transit normalization. No unverified multiplier asymptotic is needed for the result.
\end{remark}

\section{Fixed-phase obstructions and parameter-dependent limits}
\begin{lemma}[Uniform escape on compact subsets]\label{lem:escape}
If quadratic polynomials $p_{\varepsilon_n}\to p$ and $C$ is a compact subset of $A_\infty(p)$ in the finite plane, then a neighborhood of $C$ is contained in $A_\infty(p_{\varepsilon_n})$ for all sufficiently large $n$.
\end{lemma}
\begin{proof}
Choose $R$ so large that $|p_{\varepsilon_n}(z)|\ge\tfrac32|z|$ for $|z|\ge R$ and all large $n$, and also for $p$. Every point of $C$ eventually enters $\{|z|>2R\}$ under $p$. Continuity and compactness give finitely many neighborhoods on each of which a specified finite iterate lands beyond $2R$. Increasing the iteration time to their maximum preserves escape and gives a common time $k$ for all of $C$. Uniform convergence of the fixed iterates $p_{\varepsilon_n}^k\to p^k$ shows that a smaller neighborhood of $C$ is mapped outside $R$ for large $n$. The escape estimate then finishes the proof.
\end{proof}

\begin{theorem}[An open hole for every fixed finite phase]\label{thm:hole}
For every $\sigma\in\CC$, there is a nonempty open disk $U\Subset B$ with the following property. If
\[
p_{\varepsilon_n}^{N_n}\longrightarrow g_\sigma
\quad\text{locally uniformly on }B,
\]
then $U\cap J(p_{\varepsilon_n})=\varnothing$ for all sufficiently large $n$. In fact $U\cap\limsup_n J(p_{\varepsilon_n})=\varnothing$ after shrinking $U$ if necessary. Thus no Hausdorff limit of such a sequence contains the whole parabolic basin.
\end{theorem}
\begin{proof}
By Proposition~\ref{prop:coordinates}, $\phi(B)=\CC$. For the polynomial $p$, the outgoing parametrization $\psi$ is a nonconstant entire function: its extension is obtained by compositions of polynomials with the local inverse coordinate. Hence $\psi$ is unbounded by Liouville's theorem. It follows that
\[
g_\sigma(B)=\psi(\CC)
\]
is unbounded for every $\sigma$. Since $K(p)$ is compact, some $u\in B$ has $g_\sigma(u)\notin K(p)$. Choose a disk $V\Subset B$ about $u$ with $g_\sigma(\overline V)\Subset A_\infty(p)$.

Lemma~\ref{lem:escape} supplies a neighborhood $W$ of $g_\sigma(\overline V)$ which lies in $A_\infty(p_{\varepsilon_n})$ for large $n$. Transit convergence gives
$p_{\varepsilon_n}^{N_n}(\overline V)\subset W$ for large $n$. Complete backward invariance of the basin of infinity implies $\overline V\subset A_\infty(p_{\varepsilon_n})$. A smaller disk $U\Subset V$ then has a fixed positive distance from every late Julia set, proving the limsup exclusion and the final claim.
\end{proof}

In particular no condition on a critical orbit of one fixed $g_\sigma$ can remove this obstruction. For the usual filled Julia--Lavaurs set $K_\sigma\subset K(p)$, points mapped by $g_\sigma$ into $A_\infty(p)$ are deleted. The disk just constructed shows $K_\sigma\ne K(p)$, and hence $J_\sigma=\partial K_\sigma$ cannot equal $K(p)$. An equality $J_\sigma=K_\sigma$ in a suitable Lavaurs regime is a different assertion.

\begin{proposition}[A sequence realizing the upper limit]\label{prop:limsup}
There is a sequence $c_n\to1/4$, $c_n\ne1/4$, such that
\[
\limsup_n J(p_{c_n})=K(p).
\]

\end{proposition}
\begin{proof}
Choose a countable dense set $\{w_j:j\ge1\}\subset B$. At stage $k$, for each $j\le k$, Theorem~\ref{thm:cusp} allows a parameter $c_{k,j}$ with
\[
0<|c_{k,j}-1/4|<1/k,\qquad
\operatorname{dist}_\chi(w_j,J(p_{c_{k,j}}))<1/k.
\]
List these finite rows in order. The resulting parameter sequence tends to $1/4$, and every $w_j$ belongs to its limsup. The limsup is closed, so it contains $\overline B=K(p)$. Conversely every point of $A_\infty(p)$ has a neighborhood disjoint from all sufficiently late Julia sets by Lemma~\ref{lem:escape}, with infinity itself excluded by a common escape radius. Thus the limsup is contained in $K(p)$.
\end{proof}

Note the statement above does not assert convergence in the Hausdorff metric or equality of the liminf with $K(p)$.

\section{Recurrent points, closing, and rotation domains}

\begin{theorem}[Closing a nonperiodic recurrent point]\label{thm:closing}
Suppose $z$ is recurrent but not periodic for $f_{\lambda_0}$. If there exist $\lambda_n\to\lambda_0$ and periodic points $z_n$ of $f_{\lambda_n}$ with $z_n\to z$, then
\[
(\lambda_0,z)\in\JJ.
\]
The approximating periodic points need not be repelling.
\end{theorem}
\begin{proof}
Suppose instead that $(\lambda_0,z)\in\FF$. Choose a connected disk $D$ about $z$ and a parameter neighborhood $V$ with $V\times D\subset\FF$. Recurrence gives an integer $k>0$ with $f_{\lambda_0}^k(z)\in D$. Nonperiodicity gives $f_{\lambda_0}^k(z)\ne z$.

For all large $n$, both $z_n$ and $f_{\lambda_n}^k(z_n)$ belong to $D$, by convergence of the fixed $k$th iterates. The disk $D$ is contained in $F(f_{\lambda_n})$, hence in a single Fatou component. By the classification of periodic Fatou components, a periodic orbit meets each such component at most once; hence $f_{\lambda_n}^k(z_n)=z_n$. Passing to the limit gives $f_{\lambda_0}^k(z)=z$, a contradiction.
\end{proof}

\begin{definition}[Closing within the family]
A periodic rotation component $U$ has the closing property in $M$ if each nonperiodic point of $U$ is the limit of periodic points of maps $f_{\lambda_n}$ with $\lambda_n\to\lambda_0$ in $M$.
\end{definition}

\begin{corollary}[Rotation enrichment]\label{cor:rotation}
If a Siegel disk or Herman ring has the closing property in $M$, its entire grand orbit is contained in the global Julia fiber over $\lambda_0$. It suffices that the closing property hold on a dense subset of its nonperiodic points.
\end{corollary}
\begin{proof}
An irrational rotation on each invariant circle is recurrent and has no periodic points. Thus every point in a Herman ring, and every point except the center of a Siegel disk, is recurrent and nonperiodic for the return map, and also for the original map. Apply Theorem~\ref{thm:closing}. Closedness of $\JJ$ supplies the disk center, and also proves the dense-subset variant. Complete invariance (Proposition~\ref{prop:invariance}) supplies every forward and backward component of the grand orbit.
\end{proof}

\subsection{Herman rings: ambient instability and relative persistence}
\paragraph{Classical instability input.}
Ma\~n\'e's theorem on the instability of Herman rings \cite{ManeHerman} excludes structural stability, in the full degree-$d$ rational-map space, for a map possessing a Herman ring. We use this as an external theorem. Here structural stability means that all maps in an ambient neighborhood are topologically conjugate to the given map on the sphere. This must be distinguished from normality on a Fatou component for one fixed map and from persistence along a restricted deformation family.

\begin{proposition}[Persistence along quasiconformal conjugacies]\label{prop:herman-qc}
Let $f,g\in\Rat_d$ and suppose $h:\PP\to\PP$ is a quasiconformal conjugacy, $h\circ f=g\circ h$. If $H$ is a periodic Herman ring of $f$, then $h(H)$ is a periodic Herman ring of $g$ with the same period. This assertion concerns the conjugacy class and does not assert persistence on an open subset of $\Rat_d$.
\end{proposition}
\begin{proof}
Uniform continuity of $h$ and $h^{-1}$ on the sphere transfers local equicontinuity of the iterates of $f$ to that of $g$, and conversely. By the equivalence of normality and local spherical equicontinuity for holomorphic maps, $h$ maps the Fatou set of $f$ onto that of $g$. It therefore maps components to components, preserves their periods and their topological connectivity. Hence $h(H)$ is a periodic doubly connected Fatou component. The classification of periodic Fatou components of rational maps identifies it as a Herman ring.
\end{proof}

Ambient structural instability alone is not the pointwise assertion needed in this paper. For each $z\in H$ that assertion is
\[
\forall\, U\ni f\text{ in }\Rat_d\quad
\forall\, V\ni z\text{ in }\PP\quad
\exists\,g\in U:\ J(g)\cap V\ne\varnothing.
\]
It is exactly $(f,z)\in\JJ$. Structural instability only excludes a neighborhood of mutually conjugate maps; its statement does not specify Julia points near every prescribed interior point of the ring. Corollary~\ref{cor:rotation} supplies the required pointwise conclusion when closing is verified within the original fixed-degree family. This is one sufficient route. Theorem~\ref{thm:rotation-full} below supplies a second route in the full family: joint normality forces open persistence, which contradicts density of stable maps and Ma\~n\'e\'s theorem. Consequently Bers models constructed on a quasiconformal deformation locus cannot be treated as ambient stable neighborhoods of a map with a Herman ring.

\subsection{Parabolic enrichment through Siegel parameters}
There is a second route to parabolic enrichment: approximate the parameter by Siegel parameters and use closedness of the global Julia set. The geometric accumulation needed for this route is stated explicitly below; it is not inferred merely from convergence of the parameters.

For a periodic Siegel disk $\Delta$ of period $p$ for $f$, define its grand orbit by
\[
S(f,\Delta)=\bigcup_{k\ge0}f^{-k}
\left(\bigcup_{j=0}^{p-1}f^j(\Delta)\right).
\]
All closures and distances in this subsection are spherical. Write
$\mathcal J_\lambda=\{z:(\lambda,z)\in\JJ\}$ for the global Julia fiber; this can be strictly larger than $J(f_\lambda)$.

\begin{lemma}[The Siegel-to-parabolic closure principle]\label{lem:siegel-parabolic}
Let $\lambda_n\to\lambda_0$ in the given parameter space $M$. Suppose $f_{\lambda_n}$ has a periodic Siegel disk $\Delta_n$, and put $S_n=S(f_{\lambda_n},\Delta_n)$. Let $B_0$ be the full basin of a parabolic cycle of $f_{\lambda_0}$, including all preperiodic components. Assume that
\begin{enumerate}
\item $\Delta_n\subset\mathcal J_{\lambda_n}$ for every $n$; it suffices that these disks have the closing property in $M$;
\item the grand orbits satisfy
\begin{equation}\label{eq:siegel-accumulation}
B_0\subset\limsup_{n\to\infty}\overline{S_n}.
\end{equation}
\end{enumerate}
Then $B_0\subset\mathcal J_{\lambda_0}$.
\end{lemma}
\begin{proof}
Corollary~\ref{cor:rotation} gives the first assumption when closing is available. Complete invariance of the global Julia set and closedness of its fibers imply
\[
\overline{S_n}\subset\mathcal J_{\lambda_n}.
\]
Fix $z\in B_0$. By \eqref{eq:siegel-accumulation}, there are indices $n_j\to\infty$ and points $z_j\in\overline{S_{n_j}}$ with $z_j\to z$. Thus $(\lambda_{n_j},z_j)\in\JJ$, and these pairs converge to $(\lambda_0,z)$. Since $\JJ$ is closed in $M\times\PP$, the limit also belongs to $\JJ$.
\end{proof}

\paragraph{Actual Julia points and the diagonal choice.}
The conclusion can also be expressed directly using fiber Julia sets. Fix local coordinates near $\lambda_0$ and use a compatible product metric. For each sufficiently large $j$, the definition of $\JJ$ supplies a parameter $\eta_j$ and a point $w_j\in J(f_{\eta_j})$ at product distance less than $1/j$ from $(\lambda_{n_j},z_j)$. Consequently $\eta_j\to\lambda_0$ and $w_j\to z$. The parameters $\eta_j$ need not be the original Siegel parameters. This proves membership in the global Julia fiber and does not assert that $z\in\limsup_n J(f_{\lambda_n})$ for the original sequence.

\paragraph{Quantifiers and the remaining geometric input.}
The upper-limit condition means that every neighborhood of each $z\in B_0$ meets $S_n$ for arbitrarily large $n$. Different points may use different subsequences. A single Hausdorff limit is unnecessary. In fact the proof also works if the entire Siegel-parameter sequence depends on $z$. If the condition is established only for immediate components, complete backward invariance supplies the remaining basin components.

Convergence $\lambda_n\to\lambda_0$ alone does not prove \eqref{eq:siegel-accumulation}. One must establish that inclusion for the chosen perturbations and verify closing inside the same parameter family. Thus the lemma is an alternative to the phase-realization method, conditional on a precise geometric accumulation statement.

The next theorem concerns the \emph{full} coefficient space $\Rat_d$.
For a restricted subfamily, pointwise closing or a suitable independent
transversality argument must be established inside that subfamily.

\begin{theorem}[Global Julia enrichment of periodic rotation domains]
\label{thm:rotation-full}
Let $f_0\in\Rat_d$, $d\ge2$. If $U$ is a periodic Siegel disk or a
periodic Herman ring of $f_0$, then its entire grand orbit is contained
in the global Julia fiber $\mathcal J_{f_0}$ for the full family $\Rat_d$.
\end{theorem}
\begin{proof}
Put $R_f=f^q$, where $q$ is the period of $U$, and suppose for a
contradiction that $(f_0,z)\in\FF$ for some noncentral $z\in U$.
Let $C$ be the invariant analytic circle through $z$ in a rotation
coordinate. Complete invariance of $\FF$ and irrationality of the
rotation show that the forward translates of a small neighborhood of
$z$ cover a compact annular neighborhood $A$ of $C$, still contained
in the global Fatou fiber. Compactness gives a parameter
neighborhood $W$ such that $W\times A\subset\FF$ (enlarging $A$
slightly before this step). Joint normality and equicontinuity then
give, on every smaller compact rotation band,
\begin{equation}\label{eq:rotation-uniform-iterates}
 \sup_{w\in A'}\chi(R_f^n(w),R_{f_0}^n(w))\longrightarrow0
 \quad\text{as }f\to f_0,
 \qquad\text{uniformly in }n\ge0.
\end{equation}
This common step is the argument behind both cases.

\emph{Siegel case.}
Choose a sphere chart and an invariant circle $C$ so that the
closed disk $\overline D$ bounded by $C$ and a slightly larger
rotation disk are compact in the chart. Choose a thin closed annulus
$L\Subset U$ about $C$, within the latter disk, and write $K$ for
its planar polynomial hull. Because $U$ is simply connected and
contains the disk bounded by $C$, we may choose $L$ with $K\Subset U$.
By \eqref{eq:rotation-uniform-iterates}, $R_f^n(C)\subset L$ for all
$n\ge0$ and all $f$ sufficiently close to $f_0$. Shrinking $W$,
$R_f$ is holomorphic on a neighborhood of $K$. The maximum
principle, applied to every polynomial in the image coordinate,
and induction on $n$ imply $R_f^n(\overline D)\subset K$. Thus
$\{R_f^n\}$ is normal on $D$ for all $f\in W$.

The center $a_0$ of the Siegel disk is a period-$q$ point with
irrational multiplier of modulus one. Such a point can be
approximated in $\Rat_d$ by repelling fixed points of the $q$th
iterate.

\emph{Herman case.}
Choose nested compact rotation bands
$A_1\Subset\operatorname{Int}A_2\Subset U$ around $C$.
Equation~\eqref{eq:rotation-uniform-iterates} gives
$R_f(A_1)\subset\operatorname{Int}A_2$ for all nearby $f$.
The band $A_2$ lies in a periodic Fatou component $G_f$ of $R_f$.
Choose distinct $u,v\in A_1$; their $R_{f_0}$-orbits remain a
positive spherical distance apart, and by the same uniform
approximation so do the $R_f$-orbits. Hence $G_f$ is neither
attracting nor parabolic. Repelling periodic points of $f_0$
may be chosen in the two complementary components of $\PP\setminus C$
(the boundaries of the original Herman ring lie on both sides).
They continue to repelling periodic points on the respective sides
for nearby $f$. Since $G_f$ cannot contain either such point,
$C$ is not null-homotopic in $G_f$; in particular $G_f$ is not a
Siegel disk. By the classification of periodic Fatou components,
$G_f$ must be a Herman ring. This would make Herman rings persist
throughout an open neighborhood in $\Rat_d$, contradicting the
density of structurally stable rational maps and Ma\~n\'e's theorem
on the instability of Herman rings \cite{MS,ManeHerman}.

We have excluded each noncentral point in $U$. The center of a
Siegel disk belongs to $\JJ$ by closure (and also by the periodic
point argument above). Complete invariance of $\JJ$ supplies the
entire grand orbit in either case.
\end{proof}

\begin{remark}[The closing lemma of Forn\ae ss--Sibony]
\label{rem:FS-closing}
Forn\ae ss and Sibony \cite{FS} establish approximation of
nonperiodic recurrent trajectories by periodic trajectories of
nearby holomorphic maps, notably for Siegel disks and, under an
annular transversality condition, Herman rings. Their local Siegel
normalization has the form $F_t(z)=tz+O(z^2)$; in the annular model
$H_t(\zeta)=a_1(t)\zeta+\sum_{j\ne1}a_j(t)\zeta^j$ one requires a
nonzero first-order multiplier variation. This gives an alternative
route to Corollary~\ref{cor:rotation} whenever the needed
perturbations are realized by the \emph{specified} parameter
family. Their general rational perturbation construction for a
Herman ring need not preserve the original degree, so it should
not be substituted silently for the fixed-degree argument above.
The criterion concerns \emph{nonperiodic recurrent points}; it
does not assert that all periodic Fatou points belong to the global
Julia set.
\end{remark}

\begin{remark}[Periodic-point dichotomy in the full rational family]
\label{rem:periodic-global-julia}
For $f\in\Rat_d$, every periodic point $a$ satisfies the precise
alternative
\[
 (f,a)\in\JJ_{\Rat_d}
 \quad\Longleftrightarrow\quad
 a\text{ is not attracting (including superattracting).}
\]
Indeed, repelling, parabolic, and Cremer periodic points belong to
the ordinary Julia set $J(f)$, hence automatically to the global
Julia fiber.  A periodic point at the center of a Siegel disk belongs
to the global Julia fiber by Theorem~\ref{thm:rotation-full}, although
it lies in the ordinary Fatou set $F(f)$.  Attracting and
superattracting periodic points, on the contrary, lie in the global
Fatou set by Proposition~\ref{prop:attraction}.  This is a statement
about the \emph{full} family $\Rat_d$; its Siegel-center implication
need not hold for an arbitrary restricted family (for example, a
constant family).
\end{remark}

\begin{corollary}[The full-family characterization without parabolic cycles]\label{cor:full-no-parabolic}
If $f_0\in\Rat_d$ has no parabolic cycle, its global Fatou fiber in the full family is exactly the union of its attracting basins. With parabolic cycles the same conclusion holds provided each full parabolic basin satisfies either the phase-realization criterion or Lemma~\ref{lem:siegel-parabolic}.
\end{corollary}
\begin{proof}
Attracting basins persist. The fiber Julia set and all grand orbits of periodic rotation components lie in $\JJ$ by the definition and the two preceding theorems. Sullivan's no-wandering-domain theorem and the Fatou classification leave only parabolic basins; the stated extra hypothesis covers these when present.
\end{proof}

This algebraic splitting does not establish analytic realization of every Lavaurs phase. That issue, and the accumulation condition in Lemma~\ref{lem:siegel-parabolic}, remain separate analytic requirements.

\subsection{The resulting global Fatou fiber}
Let $\mathcal A(f_0)$ denote the union of the basins of all attracting cycles of $f_0$.
\begin{corollary}[Fatou fibers under enrichment]\label{cor:classification}
Suppose every periodic Siegel disk and Herman ring of $f_0$ has the closing property in the given family. For each parabolic cycle of $f_0$, suppose either that the phase-realization hypothesis of Theorem~\ref{thm:parabolic} holds within the given family for every incoming petal, or that its full basin satisfies the hypotheses of Lemma~\ref{lem:siegel-parabolic}. Then
\[
\FF\cap(\{\lambda_0\}\times\PP)
=\{\lambda_0\}\times\mathcal A(f_0).
\]
A hypothesis concerning an absent type of component is vacuous. In particular, if there are neither parabolic nor rotation components, the conclusion is unconditional.
\end{corollary}
\begin{proof}
Attracting basins lie in $\FF$ by persistence of attraction. Fiber Julia points lie in $\JJ$ by definition. The Fatou classification and the no-wandering-domain theorem for rational maps imply that every remaining Fatou point is eventually in a periodic attracting, parabolic or rotation component \cite{Milnor}. Rotation components and their preimages lie in $\JJ$ by Corollary~\ref{cor:rotation}. Every parabolic basin is contained in $\JJ$ by Theorem~\ref{thm:parabolic} or Lemma~\ref{lem:siegel-parabolic}, according to the applicable hypothesis. These alternatives exhaust the sphere.
\end{proof}

For the full coefficient family the Siegel and Herman hypotheses follow from Theorem~\ref{thm:rotation-full}; parabolic enrichment remains subject to the separate phase-realization condition.

The parameter projection of a global Fatou component need not be a hyperbolic parameter component: the persistent basin of infinity in the quadratic polynomial slice projects over all quadratic parameters, including the cusp. Thus the appropriate base for an individual Fatou-component family is its marked persistence domain, rather than a hyperbolic component selected without reference to that basin.

\section{Fiber models and the multiplier--torus construction}
For a simply connected periodic Fatou component $U$, the return map $f^p:U\to U$ is proper; under a Riemann map $\varphi:\DD\to U$, its conjugate is a finite Blaschke product.

A lift through an unbranched surface covering cannot be an automorphism if the original return map is branched: local degrees multiply under composition. 

\subsection{Bottcher coordinates and their parameter normalization}
\begin{theorem}[A local holomorphic Bottcher coordinate]\label{thm:boettcher}
Let $F_t$ be a holomorphic family of germs fixing $0$, with constant local degree $D\ge2$, written
\[
F_t(z)=a(t)z^D(1+u(t,z)),\qquad a(t)\ne0,\quad u(t,0)=0.
\]
Locally in parameter choose a holomorphic root $b(t)^{D-1}=a(t)$. There is a jointly holomorphic germ $w_t$ with
\[
w_t(F_t(z))=w_t(z)^D,\qquad w_t(0)=0,\qquad w_t'(0)=b(t).
\]
It is unique with this derivative and is locally conformal in $z$.
\end{theorem}
\begin{proof}
Shrink the parameter neighborhood to have compact closure and choose a common small disk on which $|u|<1/2$ and $|F_t(z)|\le |z|/2$. Use the logarithm $L_t(z)=\log(1+u(t,z))$ with $L_t(0)=0$. The series
\[
v_t(z)=\sum_{k=0}^{\infty}D^{-k-1}L_t(F_t^k(z))
\]
converges locally uniformly jointly in $(t,z)$, since the logarithms are uniformly bounded and the weights are summable. It defines a holomorphic function with $v_t(0)=0$. Reindexing gives $Dv_t=L_t+v_t\circ F_t$. Set $w_t(z)=b(t)z\exp(v_t(z))$. Then
\[
w_t(F_t(z))=b(t)a(t)z^D\exp(L_t(z)+v_t(F_t(z)))
=b(t)^Dz^D\exp(Dv_t(z))=w_t(z)^D.
\]
The derivative at zero is $b(t)\ne0$. For uniqueness, the ratio of any two such coordinates is a nonvanishing germ with value $1$ at zero. Its logarithm $h_t$ obeys $h_t\circ F_t=Dh_t$. Iteration yields $h_t(z)=D^{-n}h_t(F_t^n(z))\to0$; hence the coordinates agree.
\end{proof}

If a simply connected superattracting immediate basin has no other critical point of its return map, Riemann--Hurwitz and the Blaschke model imply that the return is conformally conjugate to $z\mapsto z^D$ on $\DD$. This standard single-fiber fact does not establish a jointly normalized parameter model.

The local theorem applies on a superattracting parameter stratum of constant local degree, not on an arbitrary open hyperbolic component. Its normalization is a holomorphic root of the leading coefficient, not a requirement that a varying complex derivative be positive real. Global gluing can have monodromy: for $F_a(z)=az^D$, $a\in\CC^*$ and $D>2$, a global normalized coordinate would require $b(a)^{D-1}=a$. The winding number around $0$ makes such a single-valued root impossible. Local coordinates or an appropriate parameter cover are therefore necessary.

\subsection{Automorphism lifts on regular domains}
\begin{theorem}[A lift after removal of ramification]\label{thm:regularlift}
Let $V$ be a connected hyperbolic Riemann surface and $F:V\to V$ an unbranched surjective holomorphic covering. For a universal covering $\pi:\DD\to V$, there is $\gamma\in\operatorname{Aut}(\DD)$ such that
\[
F\circ\pi=\pi\circ\gamma.
\]
\end{theorem}
\begin{proof}
The composition $F\circ\pi$ is a covering with simply connected domain and is therefore another universal covering of $V$. Uniqueness of universal coverings supplies an isomorphism $\gamma:\DD\to\DD$ over $V$. The covering maps are locally biholomorphic, so the isomorphism and its inverse are holomorphic.
\end{proof}

This single-fiber theorem allows $F$ itself to be noninjective. It does not make $F$ a group action on $V$, and does not assert a holomorphic family of universal coverings. For a basin of a return map, a regular domain must be open and its restriction must actually be a covering onto itself. Removing just the unclosed grand orbit of critical points does not ensure openness; its accumulation points, including the attracting point, must be considered. The critical points to consider are those of the return map $f^p$, not merely those of $f$ lying in one selected component. A Bers-fiber construction additionally needs parameter-dependent coverings, markings, and transition maps; these are not supplied by Theorem~\ref{thm:regularlift}.

Let $\mathcal C$ be the main cardioid and $a_c$ its attracting fixed point. Its multiplier $\lambda=2a_c$ gives
\[
a_c=\lambda/2,\qquad c=\lambda/2-\lambda^2/4,\qquad |\lambda|<1.
\]
The formula is injective on $\DD$: equality for two distinct multipliers would force their sum to be $2$, impossible inside $\DD$. Its image is exactly the set of parameters with an attracting fixed point, so it identifies $\DD$ with $\mathcal C$.

\begin{proposition}[The punctured-cardioid cover and orbit torus]\label{prop:torus}
The map
\[
\HH\longrightarrow\mathcal C\setminus\{0\},\qquad
\tau\longmapsto\tfrac12e^{2\pi i\tau}-\tfrac14e^{4\pi i\tau}
\]
is a universal covering with deck transformations $\tau\mapsto\tau+k$, $k\in\mathbb Z$. For $\lambda=e^{2\pi i\tau}$,
\[
\CC^*/\langle w\mapsto\lambda w\rangle
\simeq \CC/(\mathbb Z+\tau\mathbb Z).
\]
\end{proposition}
\begin{proof}
The exponential covers $\DD^*$ universally from $\HH$, and the multiplier parametrization is biholomorphic. In the logarithmic coordinate $w=e^{2\pi i u}$, equality in $\CC^*$ identifies $u$ with $u+1$, while multiplication by $\lambda$ identifies it with $u+\tau$. Since $\operatorname{Im}\tau>0$, these periods form a lattice, proving the quotient assertion.
\end{proof}
This is the orbit torus of the extended linearizing model for a non-superattracting germ. It is not a quotient of the entire immediate basin by a group generated by $f$, since the latter map is branched. The punctured cardioid itself is not the simply connected Teichmuller space of the once-punctured torus; its universal cover is biholomorphic to that space. Identifying specific markings and modular actions requires further choices.

For the immediate basins $U_c$ in the main cardioid, the total domain $\mathcal U=\{(c,z):z\in U_c\}$ is open: a compact path from $z$ to the attracting point remains in the basin under small perturbations, by the trapping-disk argument. Restricting $\mathcal U$ to a smooth parameter arc therefore gives a smooth real three-manifold with disk fibers. Its marked uniformization is constructed in Section~\ref{sec:completion-quotients}.

\section{Regular basins and Bers fiber uniformization}\label{sec:bers}
\subsection{An invariant open regular domain}
Fix an immediate attracting basin $U$ of a return map $F=f^p$, with attracting fixed point $a\in U$. The return map $F:U\to U$ is proper and surjective. Critical points in this section always mean critical points of $F$, including those arising at intermediate stages of the cycle.

\begin{definition}[Closed critical grand orbit]\label{def:closed-critical-grand-orbit}
For $A\subset U$ define its grand orbit relative to $F:U\to U$ by
\[
\operatorname{GO}_F(A)=\bigcup_{m,n\ge0}F^{-m}(F^n(A)),
\]
where all inverse images are taken in $U$. Put
\[
E=\overline{\operatorname{GO}_F(\operatorname{Crit}(F|_U)\cup\{a\})}^{\,U},
\qquad V=U\setminus E.
\]
The closure is relative to $U$. We call $V$ the regular domain associated with this deletion; it may be empty or disconnected.
\end{definition}

\begin{proposition}[The covering on the regular domain]\label{prop:regular-domain}
One has $F^{-1}(E)=E=F(E)$ and $F^{-1}(V)=V=F(V)$. If $V\ne\varnothing$, the restriction $F:V\to V$ is a finite unbranched holomorphic covering. If a component $W$ of $V$ satisfies $F^k(W)=W$, then $F^k:W\to W$ is such a covering as well.
\end{proposition}
\begin{proof}
Write $G=\operatorname{GO}_F(\operatorname{Crit}(F|_U)\cup\{a\})$. Surjectivity of $F$ gives $F^{-1}(G)=G=F(G)$. Continuity implies $F(\overline G)\subset\overline G$. Conversely, suppose $F(x)\in\overline G$. For any neighborhood $D$ of $x$ in $U$, openness of $F$ makes $F(D)$ a neighborhood of $F(x)$, so it meets $G$. Hence $D$ meets $F^{-1}(G)=G$, proving $x\in\overline G$. This proves $F^{-1}(E)=E$; surjectivity then gives $F(E)=E$. Complementation proves the assertions for $V$.

There are no critical points in $V$, so its restriction is locally biholomorphic. For a compact $K\subset V$, properness on $U$ makes $F^{-1}(K)$ compact in $U$, and complete invariance puts it inside $V$. Thus the restriction is proper. A proper surjective local homeomorphism with finite fibers is a finite covering: choose disjoint inverse neighborhoods about the finitely many preimages of a target point; properness allows the target neighborhood to be shrunk so that no additional preimages occur outside them.

For a periodic component $W$, all intermediate images remain in $V$, so $F^k$ is locally biholomorphic on $W$. The component $W$ is closed relative to $V$; consequently the inverse image in $W$ of a compact subset of $W$ is a closed subset of a compact inverse image in $V$. Properness and the assumed surjectivity onto $W$ finish the proof.
\end{proof}
This proposition gives a legitimate domain for Theorem~\ref{thm:regularlift}. It does not claim that $E$ varies continuously with the rational map, or that the domains $V$ assemble into a holomorphic family. Such statements require hypotheses on the deformation under consideration.

For a finite-type surface $W$, multiplicativity of Euler characteristic under an unbranched degree-$e$ self-cover gives $(e-1)\chi(W)=0$.
A punctured compact hyperbolic surface has negative Euler characteristic. It therefore cannot carry a self-cover of degree greater than one. A regular attracting basin need not have that conformal type. For example, $F(z)=z^D$ on $U=\DD$ gives $E=\{0\}$ and $V=\DD^*$. Its universal cover is $\pi(\zeta)=e^{2\pi i\zeta}$ from $\HH$, and
\[
F\circ\pi=\pi\circ\gamma,\qquad \gamma(\zeta)=D\zeta\in\operatorname{Aut}(\HH).
\]
Here $\chi(\DD^*)=0$. The punctured disk is not a compact surface with finitely many punctures equipped with a complete finite-area hyperbolic metric. Its ideal boundary contains a circle, so the usual finite-area notation $T_{g,n}$ would misidentify this example.

\subsection{Marked surfaces and the Bers construction}
\begin{definition}[Marked quasiconformal deformation]
Let $S$ be a hyperbolic Riemann surface. A marking is an orientation-preserving quasiconformal homeomorphism $h:S\to S'$. Two markings $h_i:S\to S_i$ represent the same point of $T(S)$ if there is a conformal isomorphism $c:S_1\to S_2$ such that $h_2^{-1}ch_1$ is homotopic to the identity, with the specified punctures and boundary markings respected. For surfaces with ideal boundary or infinite type, the marking convention is part of the definition and is not suppressed.
\end{definition}
For a compact genus-$g$ surface with $n$ labeled punctures and $2g-2+n>0$, this is the usual finite-dimensional space $T_{g,n}$ of dimension $3g-3+n$. The Teichmuller metric is
\[
d_T([h_1],[h_2])=\frac12\inf_h\log K(h),
\]
where $h:S_1\to S_2$ ranges over quasiconformal maps in the prescribed homotopy class and $K(h)$ denotes maximal dilatation. General regular domains may instead require an infinite-dimensional Teichmuller space.

Here is a concrete convention that also specifies the ideal-boundary marking. Uniformize $S=\HH/\Gamma$, with $\Gamma$ torsion-free Fuchsian. Write $M(\Gamma)$ for the open unit ball of essentially bounded measurable Beltrami coefficients on $\HH$ satisfying
\[
\mu(\gamma z)\frac{\overline{\gamma'(z)}}{\gamma'(z)}=\mu(z)
\quad(\gamma\in\Gamma)
\]
almost everywhere. Extend $\mu$ by zero to the lower half-plane and let $w^\mu$ be the normalized quasiconformal solution of $w_{\bar z}=\mu w_z$ fixing $0,1,\infty$. Existence and uniqueness here are the measurable Riemann mapping theorem. Two coefficients are equivalent when the normalized maps agree on the lower half-plane; write $t=[\mu]\in T(\Gamma)$. This boundary-marked model is the convention used below, including when $\Gamma$ is not cofinite.

\begin{definition}[Bers fiber space and Teichmuller curve]
Set $D_t=w^\mu(\HH)$ and
\[
\mathfrak B(\Gamma)=\{(t,z):t\in T(\Gamma),\ z\in D_t\}.
\]
The domain $D_t$ is independent of the representative: equivalent normalized maps agree on the complementary lower domain and on its boundary. For $\gamma\in\Gamma$, write $\gamma_t=w^\mu\gamma(w^\mu)^{-1}$. Define
\[
\mathfrak C(\Gamma)=\mathfrak B(\Gamma)/\Gamma,
\qquad\gamma\cdot(t,z)=(t,\gamma_t(z)).
\]
Thus the fiber of $\mathfrak B$ is a simply connected quasidisk, whereas the fiber of $\mathfrak C$ is the quotient surface $D_t/\Gamma_t$.
\end{definition}
The maps $\gamma_t$ are Mobius transformations: the invariance of the extended Beltrami coefficient makes their complex dilatations zero; a conformal automorphism of the sphere is Mobius. Changing the representative leaves the normalized deformation group unchanged, since the conjugacies agree on the lower half-plane.

\paragraph{The Bers family.}
Bers' fiber-space theory supplies the complex structures, holomorphic projections, and holomorphic properly discontinuous action in this construction \cite{Bers}. In the torsion-free case the quotient map $\mathfrak B(\Gamma)\to\mathfrak C(\Gamma)$ is a holomorphic covering and is universal. The general Fuchsian-group formulation is discussed in \cite{Shen}. Local holomorphic sections of the Beltrami projection give local continuous quasiconformal trivializations. For the usual finite-type hyperbolic surface, the Bers isomorphism identifies $\mathfrak B(T_{g,n})$ with $T_{g,n+1}$, compatibly with forgetting the extra puncture.

All fibers being conformally disks does not provide a jointly holomorphic identification $\mathfrak B\simeq T(\Gamma)\times\DD$. A parameterwise choice of Riemann maps is not a proof of such an identification. The varying domains $D_t$ are retained throughout.

\subsection{Relative uniformization}
For a marked family equipped with a holomorphic classifying map
$\tau:B\to T(\Gamma)$ and an isomorphism
$\mathcal V\simeq\tau^*\mathfrak C(\Gamma)$, the universal disk
family is by definition $\tau^*\mathfrak B(\Gamma)$. If $B$ is
contractible and the fiber maps are surjective unbranched coverings,
the covering-lifting theorem supplies jointly holomorphic disk lifts;
the argument uses local holomorphic inverse branches of the covering.
The substantive question is to construct the classifying map and its
markings from the \emph{dynamical} family; this will be done below in the
attracting and invariant-Beltrami settings.

\subsection{Restriction to parameter paths}
For a classifying map $\tau:B\to T(\Gamma)$ and a smooth embedded arc $\gamma\subset B$, the disk and surface families restrict to $\mathcal D_\gamma$ and $\mathcal V_\gamma$. When $\tau|_\gamma$ is an embedding, $(b,z)\mapsto(\tau(b),z)$ identifies these restrictions with the corresponding subsets of the Bers families over $\tau(\gamma)$. Their hyperbolic three-dimensional realization requires additional hypotheses, addressed in Section~\ref{sec:completion-geometric}.

\subsection{A constructive realization by invariant Beltrami coefficients}
The classifying-map hypothesis has a concrete sufficient condition. This construction describes deformations of a fixed regular covering system; embedding those deformations into a prescribed rational coefficient family is a further problem.

\begin{theorem}[An invariant-Beltrami family of lifted coverings]\label{thm:beltrami-realization}
Let $V=\HH/\Gamma$, with $\Gamma$ torsion-free, and let $F:V\to V$ be an unbranched self-cover. Choose a lift $A\in\operatorname{Aut}(\HH)$, so $A\Gamma A^{-1}\subset\Gamma$. Let $B$ be a finite-dimensional complex parameter manifold and let $b\mapsto\mu_b\in L^\infty(\HH)$ be holomorphic, with $\|\mu_b\|_\infty<1$, satisfying
\[
\gamma^*\mu_b=\mu_b\quad(\gamma\in\Gamma),\qquad A^*\mu_b=\mu_b.
\]
Then the deformed surfaces $V_b=w^{\mu_b}(\HH)/\Gamma_b$ form a marked holomorphic family isomorphic to a Bers universal-curve pullback. The conjugate covering dynamics form a holomorphic map on this family, and their lifts are the fiber automorphisms
\[
(b,z)\longmapsto(b,A_bz),\qquad A_b=w^{\mu_b}A(w^{\mu_b})^{-1}.
\]
\end{theorem}
\begin{proof}
Extend each coefficient by zero to the lower half-plane. Since $A$ and $\Gamma$ preserve both half-planes, the extended coefficient remains invariant under these maps. The Beltrami composition formula implies that $A_b$ and the conjugate deck transformations $\gamma_b$ have zero complex dilatation on the sphere. They are therefore Mobius transformations. They preserve $D_b=w^{\mu_b}(\HH)$, and $A_b\Gamma_bA_b^{-1}\subset\Gamma_b$, so $A_b$ descends to an unbranched self-cover of $V_b$ conjugate to $F$.

The holomorphic parameter version of the measurable Riemann mapping theorem says that $b\mapsto w^{\mu_b}(z)$ is holomorphic for each fixed $z$. The Beltrami projection is holomorphic, so $\tau(b)=[\mu_b]$ is holomorphic. Define the total surface family as $\tau^*\mathfrak C(\Gamma)$, with covering space $\tau^*\mathfrak B(\Gamma)$. This supplies the required realization and its markings.

It remains to check that the descended dynamics are jointly holomorphic, rather than just holomorphic on individual fibers. Choose three distinct fixed points $z_1,z_2,z_3$ in the lower half-plane. The triples $w^{\mu_b}(z_j)$ and $w^{\mu_b}(Az_j)$ are holomorphic functions of $b$ and remain triples of distinct points. The unique Mobius transformation carrying the first triple to the second depends holomorphically on $b$, by the explicit three-point normalization formula in local projective charts. It is exactly $A_b$. Thus $(b,z)\mapsto(b,A_bz)$ is jointly holomorphic, has fiberwise inverse $A_b^{-1}$, and descends through the holomorphic covering to a jointly holomorphic map on the surface family. This proves all the assertions.
\end{proof}
The invariance conditions are linear equations on the Beltrami coefficient. Consequently any finite collection of invariant coefficients $\eta_1,\ldots,\eta_m$ gives a concrete local family $\mu_b=\sum b_j\eta_j$ whenever $\sum|b_j|\|\eta_j\|_\infty<1$. The coefficients may give equivalent marked structures; this construction does not claim that the resulting parameters are independent Teichmuller coordinates. It does give an actual holomorphic family with coherent lifted dynamics, rather than only fiberwise uniformizations.

\section{Regular orbit surfaces and critically marked stable families}\label{sec:completion-quotients}
A critically marked family has holomorphically labeled critical points, counted with multiplicity. Critical marking does \emph{not} remove the three complex directions of Mobius conjugacy. In the simple-critical stratum, a full local critically marked parameter space has dimension $2d+1$, whereas its quotient by $G=\mathrm{PSL}_2(\CC)$ has dimension $2d-2$. Locally, away from isotropy, a \emph{normalized full critically marked slice} $B$ of dimension $2d-2$ is transverse to the conjugacy orbits; the full family is reconstructed from $B$ by the three additional Mobius parameters. If three distinct critical sections are not available, the normalization must use other holomorphically marked, dynamically distinguishable sections, such as a repelling periodic point. At a map with residual automorphisms, the local moduli description is an orbifold quotient rather than a globally injective product. These distinctions follow the dynamical deformation-space viewpoint of \cite{MS,AstorgTeich}.

A marked quasiconformal deformation chart additionally specifies normalized conjugacies $h_bf_0=f_bh_b$, arising from a holomorphic family of invariant Beltrami coefficients \cite{MS}. \emph{Fullness and critical marking do not by themselves imply the existence of those holomorphic Beltrami representatives.} The surface markings used below are part of the additional data.

\subsection{Attracting orbit surfaces}
Let $f$ be rational of degree at least two, and let $a$ belong to an attracting cycle of exact period $p$, with multiplier $0<|\mu|<1$. Let $\mathcal A$ be the full basin of that cycle. Choose a small disk $D$ about $a$ and a univalent Koenigs coordinate $\phi:D\to D(0,\rho)$ such that
\[
\phi(a)=0,\qquad \phi\circ f^p=\mu\phi,\qquad f^p(D)\subset D.
\]
For a set $E$, write $\operatorname{GO}_f(E)=\{z:f^m(z)=f^n(e)\text{ for some }e\in E,\ m,n\ge0\}$. Put
\[
\mathcal A^\circ=\mathcal A\setminus\operatorname{GO}_f(a),\qquad
E_\mu=\CC^*/\mu^{\mathbb Z}.
\]
For $z\in\mathcal A^\circ$, choose $N$ with $f^N(z)\in D$, and define
\[
q(z)=[\phi(f^N(z))]\in E_\mu.
\]

\begin{theorem}[The attracting grand-orbit quotient]\label{thm:completion-quotient}
The map $q$ is well defined, surjective, holomorphic, and open. Its fibers are exactly the grand orbits of $f$ in $\mathcal A^\circ$. Let
\[
P=\{q(c):c\in\operatorname{Crit}(f)\cap\mathcal A^\circ\},\qquad
V=\mathcal A^\circ\setminus q^{-1}(P).
\]
Then $P$ is finite, $V$ is open and completely invariant within $\mathcal A$, and
\[
V/\!\sim_{\mathrm{GO}}\ \simeq\ E_\mu\setminus P.
\]
The quotient topology is Hausdorff and its complex structure is the one displayed. On $V$ the quotient map is locally biholomorphic. If $n=|P|\ge1$, the quotient is a finite-area hyperbolic surface of type $(1,n)$.
\end{theorem}
\begin{proof}
Two sufficiently late entrances into $D$ differ by a multiple of $p$; the coordinate values therefore differ by a power of $\mu$. This proves independence of $N$. Locally a common $N$ works for all nearby $z$, so $q$ is holomorphic. It is locally the composition of a nonconstant iterate, $\phi$, and the unbranched quotient $\CC^*\to E_\mu$, hence is open, even at its branch points. Every class in $E_\mu$ has a representative $u$ with $0<|u|<\rho$, so $\phi^{-1}(u)$ proves surjectivity.

If two points have a common forward iterate, their $q$-values agree. Conversely, suppose $q(z)=q(w)$. After choosing entrances into $D$, their coordinate values are $u$ and $v$ with $u=\mu^jv$ for some integer $j$. Interchange the points if necessary so that $j\ge0$. Univalence of $\phi$ gives equality after $j$ further return iterates of one entrance. Thus $z,w$ have a common forward iterate. Since $q$ is an open surjection, it induces a homeomorphism from the quotient onto $E_\mu$.

For $c\in\mathcal A^\circ$, the fiber $q^{-1}(q(c))$ is its grand orbit by the preceding argument. Consequently $q^{-1}(P)$ is precisely the union of critical grand orbits not already removed. It is closed in $\mathcal A^\circ$, since $P$ is a finite subset of a Hausdorff surface. The asserted invariance follows from $q\circ f=q$. At a point of $V$, no forward iterate is critical, so the derivative of the local formula for $q$ is nonzero. Restriction of the open quotient map proves the claimed quotient description.

Choose a logarithm of $\mu$ and set $\tau=(2\pi i)^{-1}\log\mu$. Since $\operatorname{Im}\tau=-\log|\mu|/(2\pi)>0$, exponentiation identifies
\[
E_\mu\simeq\CC/(\mathbb Z+\tau\mathbb Z).
\]
Removing $n\ge1$ points gives Euler characteristic $-n<0$. The uniformization theorem supplies the complete finite-area hyperbolic metric and disk universal cover.
\end{proof}

This supplies a direct proof of the attracting part of the quotient description in \cite[Theorem 6.5]{MS}. The deletion of the attracting cycle is essential: the cycle can be a limit of a critical orbit without itself belonging to its grand orbit. For the usual rational attracting quotient, the nonempty-puncture conclusion is part of that classical theorem. Our construction explicitly retains $n\ge1$ whenever hyperbolic uniformization is invoked.

\begin{remark} Superattracting basins require the foliated part of the deformation theory, not this surface quotient.
\end{remark}

\subsection{Holomorphic realization of the quotient family}
Let $B$ be a sufficiently small contractible parameter ball in a critically marked family, with a marked attracting cycle $a_b$ of period $p$ and $0<|\mu(b)|<1$. Assume the critical points attracted to this cycle remain in that basin and that their grand-orbit incidence relations, including landing on the cycle, are constant on $B$. These assumptions hold on a marked quasiconformal deformation chart. They are not implied by critical labeling alone.

\begin{theorem}[A family of punctured tori]\label{thm:completion-family}
The quotients of Theorem~\ref{thm:completion-quotient} form a holomorphic family
\[
\mathcal S=\mathcal E\setminus\bigcup_{j=1}^n s_j(B)\longrightarrow B,
\qquad
\mathcal E=(B\times\CC)/\{w\mapsto w+m+\ell\tau(b)\},
\]
where $m,\ell\in\mathbb Z$, $\tau(b)=(2\pi i)^{-1}\log\mu(b)$, and the $s_j$ are disjoint holomorphic sections. It has a relative holomorphic grand-orbit quotient map from the regular basin family. If $n\ge1$, a choice of surface marking gives a holomorphic map $\eta:B\to T_{1,n}$ and a fiber-preserving isomorphism
\[
\mathcal S\simeq\eta^*\mathfrak C_{1,n}.
\]
In particular $\eta^*\mathfrak B_{1,n}\to\mathcal S$ is a simultaneous disk uniformization.
\end{theorem}
\begin{proof}
The marked cycle and its multiplier depend holomorphically on $b$ by the implicit function theorem. In a coordinate centered at $a_b$, write the return map as $F_b(z)=\mu(b)z+O(z^2)$. After shrinking $B$ and a common disk, choose $q<1$ with $|F_b(z)|\le q|z|$ and $q^2<\inf_B|\mu(b)|$. The differences between successive functions $\mu(b)^{-N}F_b^N(z)$ are bounded by a constant times $(q^2/\inf_B|\mu|)^N|z|^2$. Their series converges uniformly on compact subsets, giving a jointly holomorphic normalized Koenigs coordinate. Its derivative at the fixed point is one, so it is uniformly univalent after another shrinking.

For each critical grand orbit choose one representative $c_j(b)$ not eventually on the cycle. Some fixed iterate $f_b^{N_j}(c_j(b))$ lies in the Koenigs disk for all $b$ close enough to the base point. Its coordinate $u_j(b)$ is holomorphic and nonzero. A local logarithm gives the section represented by $(2\pi i)^{-1}\log u_j(b)$ modulo $\mathbb Z+\tau(b)\mathbb Z$. Constancy of orbit relations makes these sections disjoint; additional critical labels in the same grand orbit give the same section.

The lattice action is free and properly discontinuous. Indeed on compact parameter sets $\operatorname{Im}\tau$ is bounded below by a positive number and $\operatorname{Re}\tau$ is bounded. A bounded displacement bounds first $\ell$ and then $m$. This proves proper discontinuity on the total space and constructs the complex torus family. Removing the disjoint sections gives $\mathcal S$.

Near any regular basin point a fixed entrance iterate works on a product neighborhood, so the same formula as for $q$ defines a jointly holomorphic relative quotient. The derivative in the dynamical variable is nonzero on the regular locus. The proof of Theorem~\ref{thm:completion-quotient} works in every fiber and gives the required identification.

The compact torus family is locally smoothly trivial; one may see this directly by the real-linear identifications of its lattices. On a smaller ball its finitely many moving marked points are carried to one another by a smooth isotopy supported in disjoint disks. This supplies a topological marking of the punctured fibers. The universal property of Teichmuller space for a marked holomorphic family, and Bers' fiber-space theorem, now give the holomorphic classifying map and the displayed isomorphism. See \cite{Bers}.
\end{proof}

The dynamics descends to the identity on $\mathcal S_b$; its nontrivial lift acts on the regular basin and its universal cover.

\subsection{Uniformization of Fatou components over hyperbolic structurally stable parameters}
\label{sec:hyperbolic-bers}
The main uniformization statement is local over \emph{parameters}, global over the \emph{chosen Fatou component}, and requires a normalized dynamical deformation chart. This separates hyperbolicity and structural stability from the additional global descent and monodromy problems. The underlying dynamical deformation theory is that of McMullen--Sullivan \cite{MS}; the simultaneous universal-cover construction is Bers' \cite{Bers}.

\begin{theorem}[Bers uniformization on a hyperbolic stable chart]\label{thm:completion-fatou}
Let $b_0$ be a hyperbolic and structurally stable parameter in a holomorphic degree-$d$ family. Let $B\Subset M$ be a sufficiently small contractible marked deformation chart containing $b_0$. More precisely, suppose $B$ carries normalized quasiconformal conjugacies
\[
 h_b\circ f_{b_0}=f_b\circ h_b,\qquad h_{b_0}=\operatorname{id},
\]
whose Beltrami coefficients $\nu_b$ depend holomorphically on $b$ as elements of $L^\infty(\PP)$ and satisfy $\|\nu_b\|_\infty<1$. Let $U_0$ be \emph{any} Fatou component of $f_{b_0}$, and put $U_b=h_b(U_0)$.

Then the following hold:
\begin{enumerate}
\item The total space $\mathcal U=\{(b,z):b\in B,\ z\in U_b\}$ is open in $B\times\PP$, and $U_b$ is a Fatou component of $f_b$. The global Julia and Fatou sets on $B$ coincide with the fiberwise ones, as in Proposition~\ref{prop:stable-graph}.
\item Fix a uniformization $U_0\simeq\HH/\Gamma$ with $\Gamma$ torsion-free. The pulled-back Beltrami coefficients determine a holomorphic classifying map
\[
 \tau_U:B\longrightarrow T(\Gamma)
\]
and a fiber-preserving biholomorphism of holomorphic families
\[
 \mathcal U\simeq\tau_U^*\mathfrak C(\Gamma).
\]
In particular the projection
\[
 \mathcal D_U:=\tau_U^*\mathfrak B(\Gamma)\longrightarrow\mathcal U
\]
is a holomorphic covering whose restriction to every fiber is the universal disk covering. No biholomorphism $\mathcal D_U\simeq B\times\DD$ is asserted.
\item If $U_0$ is periodic of period $p$, the holomorphic return map $(b,z)\mapsto (b,f_b^p(z))$ admits a jointly holomorphic lift to $\mathcal D_U$ after a lift is chosen at one point. Each fiber lift is a disk automorphism if the return map $f_b^p:U_b\to U_b$ is an unbranched covering. If the return map has a critical point, its lift is not an automorphism.
\end{enumerate}
The theorem is a \emph{local} statement on $B$: it does not imply that all components over an entire hyperbolic component admit a common global marking or globally single-valued chosen lifts.
\end{theorem}
\begin{proof}
Dynamical conjugacy sends each Fatou component onto a Fatou component, hence $U_b=h_b(U_0)$. Joint continuity of the normalized quasiconformal solutions implies that $\mathcal U$ is open: if $z=h_{b_0}(w)$ with $w\in U_0$, choose a small closed disk $K\Subset U_0$ around $w$; the homeomorphisms $h_b$ and their inverses vary locally uniformly, so nearby $(b,z')$ belong to $\{b\}\times h_b(U_0)$. The Julia assertion is Proposition~\ref{prop:stable-graph}.

Choose a universal cover $\pi:\HH\to U_0$ and pull back the restriction of $\nu_b$ to $U_0$ by $\pi$. Its pullback is $\Gamma$-invariant and depends holomorphically on $b$ in $L^\infty$. Extend it by zero to the lower half-plane. Let $w_b$ be the normalized quasiconformal solution, $D_b=w_b(\HH)$ and $\Gamma_b=w_b\Gamma w_b^{-1}$. Invariance implies that $\Gamma_b$ consists of Mobius transformations. The holomorphic Teichmuller projection gives $\tau_U(b)=[\pi^*\nu_b]$. By the parameter-dependent measurable Riemann mapping theorem, the Bers family $\{(b,z):z\in D_b\}$ and its quotient $D_b/\Gamma_b$ form holomorphic families.

The lift of $h_b|_{U_0}$ has the same Beltrami coefficient as $w_b$ on $\HH$. Their composition with one inverse therefore defines a conformal map from $D_b$ onto the universal cover of $U_b$, equivariant under the respective deck groups. The normalized solutions depend holomorphically on the parameter, so these quotient conformal maps define a biholomorphism of the total families. This yields the Bers pullback model. Since $\HH$ is simply connected, its deformations $D_b$ are simply connected and the claimed coverings are universal.

If $U_0$ is periodic, the return map is holomorphic over $B$ and maps $\mathcal U$ to itself. Since the disk family over a contractible ball is a topological bundle with contractible fibers, its total space is simply connected. The covering-lifting theorem applied to the return map composed with the universal covering yields a lift, unique after selecting one lifted image. On evenly covered charts the lift is a composition of holomorphic maps, hence jointly holomorphic. If the fiber return map is a surjective unbranched covering, the composite of it with a universal cover is again universal; consequently the lift is a conformal automorphism of the disk. If the return map is branched at $c$, the derivative relation $\pi_b'\!(\widetilde F_b(\zeta))\widetilde F_b'(\zeta)=(f_b^p)'(\pi_b(\zeta))\pi_b'(\zeta)$ forces a critical point of the lift above $c$, so it cannot be an automorphism.
\end{proof}

\subsection{The full critically marked family and Mobius conjugacy parameters}\label{sec:mobius-equivariant-bers}
We now isolate the parameter directions which were suppressed in the
preceding normalized construction.  Write $G=\mathrm{PSL}_2(\CC)$ and
let $\Rat_d^{\mathrm{cm}}$ denote the space of degree-$d$ rational maps
with ordered critical labels on a fixed simple-critical stratum.
Over this stratum the marking is a finite covering of $\Rat_d$; in
particular it does not decrease its dimension.  A normalized slice
is full if it maps locally biholomorphically to the critically marked
moduli space of dimension $2d-2$.  The three remaining coordinates in
a local full family correspond to conjugation by $G$, not to further
moduli of the quotient Riemann surface.  We work on a local chart with
trivial stabilizer or, equivalently, on a sufficiently small marked
cover on which the residual finite stabilizer has been resolved.

\begin{theorem}[Mobius-equivariant extension of the Bers family]
\label{thm:full-marked-mobius}
Let $d\ge2$ and let $B$ be a contractible normalized full critically
marked slice through a hyperbolic structurally stable degree-$d$ map,
contained in the simple-critical locus.  Assume that
its normalized family $b\mapsto f_b$ satisfies the hypotheses of
Theorem~\ref{thm:completion-fatou} for a selected Fatou component
$U_0$, with a chosen compatible boundary and/or surface marking.
Let $G_0\subset G$ be a sufficiently small coordinate neighborhood of
the identity for which
\[
 \Theta:G_0\times B\longrightarrow\Rat_d^{\mathrm{cm}},\qquad
 (g,b)\longmapsto
 \bigl(g\circ f_b\circ g^{-1};\,g(c_1(b)),\ldots,g(c_{2d-2}(b))\bigr)
\]
is a holomorphic chart onto its image.  Put
$F_{g,b}=g\circ f_b\circ g^{-1}$, $U_{g,b}=g(U_b)$, and
\[
 \mathcal U^{\mathrm{full}}=
 \{(g,b,z): (g,b)\in G_0\times B,\ z\in U_{g,b}\}.
\]
Then:
\begin{enumerate}
\item The map
\[
 (g,b,z)\longmapsto(g,b,g(z))
 \colon G_0\times\mathcal U_B\xrightarrow{\ \simeq\ }
 \mathcal U^{\mathrm{full}}
\]
(with the natural fiber-product interpretation) is a fiber-preserving
biholomorphism, and it intertwines $f_b$ with $F_{g,b}$.
\item If $\tau_U:B\to T(\Gamma)$ is the Bers classifying map and
$\mathcal D_B=\tau_U^*\mathfrak B(\Gamma)$, then
\[
 \tau_U^{\mathrm{full}}=\tau_U\circ\mathrm{pr}_B,
 \qquad
 \mathcal U^{\mathrm{full}}
 \simeq(\tau_U^{\mathrm{full}})^*\mathfrak C(\Gamma),
 \qquad
 \mathcal D^{\mathrm{full}}
 =(\tau_U^{\mathrm{full}})^*\mathfrak B(\Gamma)
 \longrightarrow\mathcal U^{\mathrm{full}}
\]
provides a simultaneous universal disk covering of the \emph{entire}
selected Fatou components.  The construction is equivariant under
Mobius conjugacy, with the markings transported by $g$.
\item The classifying map is constant along the $G_0$-factor.  Thus
Mobius parameters change the embedding of the dynamic fibers in
$\PP$, but do not add intrinsic marked Teichmuller moduli to this
Bers family.
\end{enumerate}
These conclusions are local in the full parameter space.  At points
with finite isotropy they descend as orbifold statements after taking
the stabilizer action into account.  No global holomorphic product
or descent over the entire hyperbolic component is asserted.
\end{theorem}
\begin{proof}
On the simple-critical stratum, $\Rat_d^{\mathrm{cm}}$ is locally a
finite cover of the smooth manifold $\Rat_d$ of dimension $2d+1$.
Conjugacy orbits have dimension three when the stabilizer is finite.
A full transverse normalized slice has complementary dimension
$2d-2$.  The differential of $\Theta$ is then an isomorphism, so the
holomorphic inverse function theorem gives the stated local chart.

Write $p_B:\mathcal D_B\to\mathcal U_B$ for the universal covering
supplied by Theorem~\ref{thm:completion-fatou}.  The map
$\mathcal U^{\mathrm{full}}\to G_0\times\mathcal U_B$ sending
$(g,b,z)$ to $(g,b,g^{-1}z)$ is holomorphic, with inverse given in
part~(1).  Under this equivalence the maps $F_{g,b}$ are conjugate to
$f_b$, hence their Fatou components and their marked conformal
structures are transported by $g$.

Set $\mathcal D^{\mathrm{full}}=G_0\times\mathcal D_B$ as a fiber
product over $B$, and define the covering by
\[
 p_{\mathrm{full}}(g,b,\zeta)
   =(g,b,g\bigl(p_B(b,\zeta)\bigr)).
\]
It is holomorphic and restricts to a universal unbranched disk
covering on every parameter fiber.  The Bers class depends only on the
transported marked conformal structure; composition with the
conformal map $g$ does not change that class.  This proves the pullback
formula for $\tau_U^{\mathrm{full}}$ and the claimed equivariance.
The assertions are made on a coordinate chart, so no conclusion
about global parameter monodromy follows.
\end{proof}

\begin{remark}[Affine polynomial versus rational families]
The full three-dimensional group $G$ acts naturally on the rational
fiber $\PP$.  A generic Mobius transformation does \emph{not}
preserve the affine line and may conjugate a polynomial skew product
into a rational one.  Consequently a theorem stated for polynomial
endomorphisms of $\CC^2$ should not automatically claim these three
conjugacy parameters: within polynomial fibers the relevant
fiberwise conjugacies are affine ($z\mapsto az+b$, $a\ne0$), with two
complex parameters.  The three-dimensional result above concerns
fibered rational dynamics on the $\PP$-bundle.
\end{remark}

\subsection{Base change and the geometric scope of the uniformization}
\label{sec:unified-fatou-curve}
Theorems~\ref{thm:completion-family}, \ref{thm:completion-fatou},
and \ref{thm:full-marked-mobius} together furnish the following
functorial principle. For a marked $C^1$ parameter path $b:I\to B$,
restricting the Fatou-component and grand-orbit families commutes
with forming their Bers pullbacks:
\[
\mathcal U_b\simeq (\tau_U\circ b)^*\mathfrak C(\Gamma_U),
\qquad
\mathcal S_b\simeq (\eta\circ b)^*\mathfrak C(S).
\]
When the regular quotient family exists and its marking continues
coherently, the second space is a smooth surface bundle isomorphic
to $S\times I$. Neither fullness in rational-map moduli nor the
three M\"obius parameters ensure that an arbitrarily prescribed
Teichm\"uller geodesic lies in the image of $\eta$.

For a \emph{realized} ray $\gamma(t)=\eta(b(t))$, the limiting
geometry depends on its direction. If the contracted foliation
is Jenkins--Strebel with cylinder cores $\alpha_j$ and initial
flat annuli $A_j$, then the Teichm\"uller deformation gives
\begin{equation}\label{eq:unified-pinching-estimate}
\operatorname{Ext}_{\gamma(t)}(\alpha_j)
\le e^{-2t}/\operatorname{mod}(A_j)\longrightarrow0.
\end{equation}
The estimate proves pinching of a marked multicurve in the
Teichm\"uller direction. It does not identify an ending lamination
of a simply degenerate hyperbolic end. That identification requires
a separately established limit in a marked Bers slice; see
Section~\ref{sec:bers-boundary-rays}.

\section{Geodesic surface bundles and their hyperbolic realizations}\label{sec:completion-geometric}
Let $S$ be one of the finite-type hyperbolic quotient surfaces above. Given a smooth Teichmuller path $\gamma:I\to T(S)$, define
\[
\mathcal S_\gamma=\gamma^*\mathfrak C(S),\qquad
\mathcal D_\gamma=\gamma^*\mathfrak B(S).
\]
These are respectively the surface bundle and its fiberwise universal disk bundle over $I$.

Local smooth trivializations of the marked family give
\[
\mathcal S_\gamma\simeq S\times I.
\]
Both bundles are smooth real three-manifolds, with boundary fibers when $I$ has endpoints. When $\gamma$ is the classifying path of a dynamical quotient family, $\mathcal S_\gamma$ realizes that family.

The fiber Poincare metrics do not determine a hyperbolic three-manifold metric on $\mathcal S_\gamma$. Mosher's theorem \cite{Mosher} concerns Gromov hyperbolicity of the canonical plane bundle over cobounded paths for closed surfaces; the punctured-surface construction below instead uses fibered hyperbolization.

\subsection{Pseudo-Anosov axes are a different hyperbolic model}
For a pseudo-Anosov homeomorphism $h:S\to S$, the infinite cyclic
cover of its hyperbolic mapping torus is a \emph{doubly degenerate}
surface-group manifold, with its two ending laminations equal to the
supports of the stable and unstable measured foliations of $h$
\cite{ThurstonFiber,BCM}. A smooth surface bundle along the
Teichm\"uller axis of $h$ has the same underlying $S\times\mathbb R$
topology, but identifying those bundles by a diffeomorphism does not
preserve fiberwise conformal structures or provide a dynamical
realization of that axis. This standard example is included only to
contrast the doubly degenerate mapping-torus cover with the singly
degenerate groups considered below.

\subsection{Infinite Teichm\"uller rays realized by dynamical grand-orbit quotients}\label{sec:ray-grandorbit}
The preceding construction gives a smooth surface bundle along any specified
Teichm\"uller path.  An infinite ray requires an additional \emph{dynamical
realization}: local holomorphic deformation charts alone do not ensure that
the entire ray lies in the image of the grand-orbit quotient family.

Fix a persistent attracting cycle of period $p$ with nonzero multiplier
$\mu(b)$, $0<|\mu(b)|<1$, on a hyperbolic structurally stable critically
marked locus.  Remove the grand orbit of the cycle and all critical grand
orbits from the full basin to obtain a regular locus $V_b$.  Assume that
its grand-orbit quotient $S_b$ is a finite-type hyperbolic surface and that
the incidence of critical grand orbits stays constant.  By
Theorems~\ref{thm:completion-quotient} and~\ref{thm:completion-family}, the
resulting marked quotient family is holomorphic on each compatible chart.
Write $q_b:V_b\to S_b$ for its quotient map.  Let $S$ be a reference
marked surface, so $S_b$ is a torus with $n\ge1$ punctures in the ordinary
attracting situation considered above.  In particular,
\[
S_b\simeq\bigl(\CC/(\mathbb Z+\tau(b)\mathbb Z)\bigr)
\setminus\{p_1(b),\ldots,p_n(b)\},\qquad
\tau(b)=\frac{\log\mu(b)}{2\pi i},
\]
with local logarithms and compatible markings.  Suppose a chosen connected
parameter domain $B$ admits a global classifying map
\[
\eta:B\longrightarrow\Teich(S),\qquad
\mathcal S_B\simeq\eta^*\mathfrak C(S).
\]
This \emph{global marked realization} is an explicit assumption: it includes
the required compatibility of charts and may fail in the presence of
monodromy.

Let $\gamma:[0,\infty)\to\Teich(S)$ be a Teichm\"uller geodesic ray and
assume it has a continuous parameter lift $b(t)$, $\eta(b(t))=\gamma(t)$.
Define
\[
\mathcal V_\gamma=\{(t,z):t\ge0,\ z\in V_{b(t)}\},
\quad
(t,z)\sim_\gamma(t',z')\ \Longleftrightarrow\
t=t'\ \text{and}\ q_{b(t)}(z)=q_{b(t)}(z').
\]

Under the stated \emph{global marked realization} and the
parameter lift $b(t)$, restriction gives the canonical marked quotient
\begin{equation}\label{eq:ray-grand-orbit}
\mathcal M_\gamma:=\mathcal V_\gamma/\!\sim_\gamma
\ \simeq\ \gamma^*\mathfrak C(S)
\ \cong_{\mathrm{smooth}}\ S\times[0,\infty).
\end{equation}
This is a smooth surface bundle with the original punctures as
noncompact fiber directions. Its quotient relation never identifies
different values of $t$. The product homeomorphism follows from
contractibility of the parameter interval, but supplies no preferred
hyperbolic metric on the total space.

M\"obius-conjugating a realized path does not change its marked classifying ray, by Theorem~\ref{thm:full-marked-mobius}; it therefore cannot supply a missing geodesic lift.

\subsection{An end of a Bers-boundary three-manifold}\label{sec:bers-boundary-rays}
Here the \emph{Bers slice} must be distinguished from the Bers fiber space
$\mathfrak B(S)\to\Teich(S)$ used above.  Fix another marked conformal
structure $X\in\Teich(S)$ and use Bers' simultaneous uniformization
\cite{BersSim} to form
\[
\mathcal B_X=\{Q(X,Y):Y\in\Teich(S)\}\subset AH(S).
\]
This is a family of marked quasifuchsian representations with one
conformal end held fixed.  Define
$\rho_t=Q(X,\gamma(t))$ and
$\Gamma_t=\rho_t(\pi_1S)$.  The same marked path $\gamma$ thus governs
\emph{both} the dynamical surface quotient and a one-parameter path in
this fixed Bers slice, but the two Bers constructions have different
geometric meanings.

\begin{proposition}[Consequences of a prescribed Bers-boundary limit]
\label{thm:ray-bers-end}
Assume the globally marked quotient realization in~\eqref{eq:ray-grand-orbit}. Suppose in addition that:
\begin{enumerate}
\item the representations $\rho_t$ converge algebraically, after
normalized conjugacy, to a discrete faithful representation
$\rho_\infty$ with image $\Gamma_\infty$;
\item $N_\infty=\HH^3/\Gamma_\infty$ has one geometrically finite end
with conformal structure $X$ and one simply degenerate end $E_+$,
without accidental parabolics (the punctures of $S$ give the
prescribed cusps);
\item the ending lamination of $E_+$ is the minimal filling lamination
$\lambda$ associated with the positive direction of $\gamma$.
\end{enumerate}
Then $[\Gamma_\infty]$ is a marked Bers-boundary group whose
end invariants are $(X,\lambda)$ with the prescribed peripheral data;
these data determine its marked conjugacy class within the specified
class by the Ending Lamination Theorem \cite{BCM}.  Moreover, after
choosing a level surface bounding $E_+$, there is a marking-preserving
homeomorphism of manifolds with boundary
\begin{equation}\label{eq:ray-bers-end}
\mathcal M_\gamma\ \cong_{\mathrm{top}}\ \overline{E_+}
\ \subset\ \HH^3/\Gamma_\infty.
\end{equation}
For punctured surfaces, interpret this after compatible truncation of
peripheral cusp neighborhoods or in the standard pared setting.
The chosen marking also gives abstract group isomorphisms
$\pi_1(S_t)\cong\pi_1(S)\cong\Gamma_\infty$.
No canonical isometry, conformal identification of level surfaces, or
literal equality of the Fuchsian uniformizing groups of $S_t$ with
$\Gamma_\infty$ is asserted.
\end{proposition}
\begin{proof}
Simultaneous uniformization places each $\rho_t$ in the fixed
Bers slice.  The assumed algebraic convergence and the prescribed
geometry of the limit establish that $\Gamma_\infty$ is a simply
degenerate Bers-boundary surface group.  The Ending Lamination Theorem
\cite{BCM} identifies its conjugacy class by the finite end conformal
structure $X$, the ending lamination $\lambda$, and the peripheral
marking data.

By tameness and the product structure of the simply degenerate
surface-group end, an end neighborhood, after the usual treatment of
cusps, is homeomorphic relative to its marking to
$S\times[0,\infty)$.  Equation~\eqref{eq:ray-grand-orbit}
gives the same smooth product for $\mathcal M_\gamma$.  Choosing
compatible marking-preserving trivializations yields
\eqref{eq:ray-bers-end}.  The group isomorphisms are induced by these
markings.  The metric on $N_\infty$ does not, however, generally
realize the varying fiberwise conformal structures $\gamma(t)$ on
chosen level surfaces.
\end{proof}

\subsection{Ending laminations and the Cannon--Thurston boundary quotient}
\label{sec:ray-cannon-thurston}
Theorem~\ref{thm:ray-bers-end} yields an identification at the level
of \emph{three-manifold topology}.  There is a distinct and sharper
quotient statement on the ideal boundary.  Identify the universal
cover of $S$ with $\HH^2$ and write
$\partial\widetilde S\cong S^1$.  For a simply degenerate surface
group as in Theorem~\ref{thm:ray-bers-end}, the Cannon--Thurston
theorems and their punctured-surface extension
\cite{MjCT,MjEL,DasMj} provide a continuous, equivariant boundary
map
\[
\operatorname{CT}_\lambda:\partial\widetilde S
\longrightarrow\Lambda(\Gamma_\infty)\subset\widehat\CC.
\]
It is surjective onto the limit set.  Let $u\sim_{\mathrm{CT}}v$
mean $\operatorname{CT}_\lambda(u)=\operatorname{CT}_\lambda(v)$.
The nontrivial fibers are described by endpoints of lifted leaves of
$\lambda$ and vertices of their complementary ideal polygons, with
the requisite cuspidal conventions.  The compact-domain quotient
mapping theorem then gives
\begin{equation}\label{eq:ray-ct}
\boxed{\quad
\partial\widetilde S/\!\sim_{\mathrm{CT}}
\ \simeq\ \Lambda(\Gamma_\infty).
\quad}
\end{equation}
This is \emph{not} the original grand-orbit equivalence: that
relation produces the Riemann surface $S_b$, whereas
\eqref{eq:ray-ct} produces the limit set of the boundary Kleinian
group.  The relation between them passes through the surface marking,
the Teichm\"uller ray and the hyperbolic end.

\begin{remark}[Pinching versus filling]
The pinching ray in the earlier subsection approaches a rational
boundary direction and yields a degenerating simple closed curve,
not the minimal filling lamination required in
Theorem~\ref{thm:ray-bers-end}.  In particular a parabolic cusp limit
must not be identified with a simply degenerate filling end.
For a pseudo-Anosov direction, the positive ending invariant is the
filling lamination $\Lambda_+$; constructing its entire parameter lift
and its Bers algebraic limit remains a separate problem.
\end{remark}

\begin{remark}[Singly versus doubly degenerate]
The pseudo-Anosov mapping-torus cover discussed above
is doubly degenerate, with end invariants
$(\Lambda_-,\Lambda_+)$.  By contrast the fixed-$X$ Bers-slice
limit in Theorem~\ref{thm:ray-bers-end} is singly degenerate,
with $(X,\Lambda_+)$ in the pseudo-Anosov case.  Identical positive
ending laminations do not make these two Kleinian groups equal or
conjugate.  Thus the hyperbolic realization of a geodesic bundle
and the boundary group of a Bers slice are separate constructions
until an appropriate comparison has been made.
\end{remark}

\begin{remark}[The dynamical and boundary tasks]
Neither critical marking nor the three M\"obius-conjugacy
parameters prove that every infinite Teichm\"uller ray lifts to
an admissible dynamical path.  The full-family construction of
Theorem~\ref{thm:full-marked-mobius} is local; continuation along a
ray requires compatible surface markings and control of monodromy.
Further, the ending invariant of an arbitrary algebraic Bers limit
cannot simply be identified with an arbitrary Thurston boundary
point; compare the subtleties of reduced Bers boundaries
\cite{Ohshika}.  Theorem~\ref{thm:ray-bers-end} is therefore a
conditional bridge for general surfaces. The punctured-torus fixed-slice
case is treated positively by Proposition~\ref{prop:thurston-bers-punctured}
below, using Minsky's classification.
\end{remark}

\subsection{Thurston--Bers boundary correspondence and arithmetic limits of closed geodesics}
\label{sec:brjuno-decoration}

For the simply degenerate end $E$ of a marked punctured-torus
Kleinian group, the \emph{virtual surface} is the underlying marked
surface $S$ of the product end $E\simeq S\times[0,\infty)$.
An ending lamination is supported on $S$, not on a canonically
embedded terminal boundary surface in $N=\mathbb H^3/\Gamma$.
Marked pleated surfaces may realize successive levels of the end;
their induced surface metrics are distinct from the translation
length spectrum of $N$.

In the once-punctured torus case the comparison of Thurston's
compactification with a fixed Bers slice is particularly concrete.
It allows the arithmetic weights in the Brjuno--Yoccoz series to
be reconstructed from \emph{intersection limits of marked closed
geodesics}.  This is stronger than assigning the series to a rotation
number by fiat, but it is not a formula in terms of the unnormalized
three-dimensional lengths of these geodesics.

Fix a marking of $S=S_{1,1}$, the standard identification
$\Teich(S)\simeq\HH$, and a conformal structure $X$ on the
oppositely oriented copy of $S$.  Thurston's compactification has
boundary
\[
 \partial_{\rm Th}\Teich(S)=\mathcal{PML}(S)\simeq
 \widehat{\mathbb R}=\mathbb R\cup\{\infty\}.
\]
The points of rational slope are projective classes of simple
closed curves; irrational slopes determine minimal filling and
uniquely ergodic laminations.  In the fixed Bers slice
$\mathcal B_X=\{Q(X,Y):Y\in\Teich(S)\}$, Minsky's punctured-torus
classification gives the corresponding boundary description
\cite{MinskyPT}.  In particular, on this \emph{fixed slice} the
marked limiting group with irrational ending invariant $\ell_\theta$
is uniquely determined by $(X,\ell_\theta)$, and the fixed-slice
extension of simultaneous uniformization is continuous.  This
special statement is stronger than the conditional assertions for
general finite-type surfaces in Proposition~\ref{thm:ray-bers-end}.

\begin{proposition}[Thurston--Bers correspondence for the marked punctured torus]
\label{prop:thurston-bers-punctured}
For the fixed $X$ above, Minsky's classification induces a
marking-dependent homeomorphism
\begin{equation}\label{eq:thurston-bers-correspondence}
 \mathcal E_X:\partial_{\rm Th}\Teich(S)
   \longrightarrow \partial\mathcal B_X.
\end{equation}
At an irrational slope $\theta$, the image is the marked singly
degenerate group $\Gamma_{X,\theta}$ with end invariants
$(X,\ell_\theta)$. At rational slope $p/q$ it is the corresponding
pinched group, with the curve of slope $p/q$ parabolic.
For any marked path $Y_t\to[\mu_\theta]$ in the Thurston
compactification,
$Q(X,Y_t)\to\Gamma_{X,\theta}$ algebraically,
with the standard normalized marking conventions.
\end{proposition}
\begin{proof}
For punctured-torus groups the pair of end invariants determines a
marked representation, and the inverse end-invariant map is
continuous; fixing one conformal end to be $X$ gives the closed-disk
parameterization of the Bers slice \cite[Theorems A and B]{MinskyPT}.
The restriction to the boundary circle is the stated homeomorphism.
The rational and irrational cases are precisely the geometrically
finite pinched and singly degenerate possibilities described by the
end invariants.
\end{proof}

\begin{definition}[Brjuno function and the Brjuno condition]\label{def:brjuno-function}
For an irrational $\theta\in(0,1)$ let
$\theta=[0;a_1,a_2,\ldots]$ have convergents $p_n/q_n$,
with $q_0=1$. Define $\alpha_0=\theta$ and
$\alpha_{n+1}=\{1/\alpha_n\}$, and set
$\beta_{-1}=1$, $\beta_{n}=\prod_{j=0}^{n}\alpha_j$.
The \emph{Brjuno function}, in the Yoccoz normalization used below, is
\begin{equation}\label{eq:brjuno-definition}
 \Phi(\theta)=\sum_{n=0}^{\infty}\beta_{n-1}
           \log\frac{1}{\alpha_n}\in(0,+\infty].
\end{equation}
The \emph{Brjuno condition} is $\Phi(\theta)<\infty$.
Equivalently, the classical denominator series
$\sum_{n\geq0}q_n^{-1}\log q_{n+1}$ is finite; the two series
need not have the same numerical value. For general irrational
$\theta\in\mathbb R$ one reduces modulo integers and takes the
fractional part. The equivalence of convergence criteria is classical.
\end{definition}

\begin{theorem}[Brjuno linearization theorem and the quadratic converse]\label{thm:brjuno-linearization}
Let $\theta\in\mathbb R\setminus\mathbb Q$, and let
$f(z)=e^{2\pi i\theta}z+O(z^2)$ be a holomorphic germ at $0$.
If the Brjuno function $\Phi(\theta)$ is finite, then $f$ is
holomorphically linearizable at $0$: there exists a locally
biholomorphic germ $h$, with $h(0)=0$ and $h'(0)\ne0$, such that
\[
 h\circ f\circ h^{-1}(w)=e^{2\pi i\theta}w.
\]
This is the sufficient Brjuno condition for arbitrary holomorphic
germs with the indicated multiplier. The converse is not asserted
for arbitrary germs (the linear rotation itself is linearizable for
any irrational $\theta$). For the normalized quadratic polynomial
$P_\theta(w)=e^{2\pi i\theta}w+w^2$, the Brjuno--Yoccoz theorem
provides the converse as well:
\[
 P_\theta\text{ is linearizable at }0
 \quad\Longleftrightarrow\quad\Phi(\theta)<\infty.
\]
\end{theorem}
\begin{proof}
The first statement is the classical Brjuno linearization theorem;
the quadratic necessity is Yoccoz's theorem. These deep results are
used here as cited external theorems, rather than reproved.
\end{proof}

\begin{remark}[Continued fractions, complete quotients, and convergents]
\label{rem:continued-fractions-arithmetic}
Let $\theta\in(0,1)\setminus\mathbb Q$. Write
\[
 \theta=[0;a_1,a_2,\ldots]
 =\cfrac{1}{a_1+\cfrac{1}{a_2+\cfrac{1}{a_3+\cdots}}},
 \qquad a_j\in\mathbb N.
\]
The complete quotients in the Brjuno series satisfy
\[
 \alpha_0=\theta,\qquad
 a_{n+1}=\left\lfloor\frac1{\alpha_n}\right\rfloor,
 \qquad \alpha_{n+1}=\frac1{\alpha_n}-a_{n+1},
 \qquad \alpha_n=[0;a_{n+1},a_{n+2},\ldots].
\]
Use the indexing $(p_{-1},q_{-1})=(1,0)$ and
$(p_0,q_0)=(0,1)$ for convergents $p_n/q_n$. Thus
\[
 p_{n+1}=a_{n+1}p_n+p_{n-1},\qquad
 q_{n+1}=a_{n+1}q_n+q_{n-1},\qquad
 \theta=\frac{p_n+\alpha_n p_{n-1}}{q_n+\alpha_n q_{n-1}}
 \quad (n\geq 0).
\]
With $\epsilon_{-1}=1$ and $\epsilon_n=|q_n\theta-p_n|$, the
alternation of the signed errors and the continued-fraction recursion
imply
\[
 \frac{\epsilon_n}{\epsilon_{n-1}}=\alpha_n,\qquad
 \epsilon_n=\prod_{j=0}^{n}\alpha_j=\beta_n.
\]
In particular, the Yoccoz-normalized Brjuno series is
\begin{equation}\label{eq:brjuno-continued-fractions}
 \Phi(\theta)=\sum_{n\geq0}\epsilon_{n-1}
 \log\frac{\epsilon_{n-1}}{\epsilon_n}.
\end{equation}
On the marked once-punctured torus, after the transverse-measure
normalization $i(\mu_\theta,\gamma_{-1})=1$, we have
$\epsilon_n=i(\mu_\theta,\gamma_n)$ for the simple closed curve
of slope $p_n/q_n$. Therefore \eqref{eq:brjuno-continued-fractions}
is exactly the intersection-weight formula used below. This is a
statement about the fixed normalization of the measured lamination;
its projective class alone determines the ratios, not the absolute scale.
\end{remark}

We now express Brjuno arithmetic using this correspondence.
Fix an irrational $\theta\in(0,1)$ and write
$\theta=[0;a_1,a_2,\ldots]$, with convergents $p_n/q_n$,
indexed by $(p_{-1},q_{-1})=(1,0)$ and
$(p_0,q_0)=(0,1)$.  Let $\gamma_n$ be the marked simple closed
geodesic of slope $p_n/q_n$; the class $\gamma_{-1}$ has slope
$\infty$.  Write $[\mu_\theta]$ for the unique projective
measured lamination of slope $\theta$, and normalize its transverse
measure by $i(\mu_\theta,\gamma_{-1})=1$.  Set
\begin{equation}\label{eq:brjuno-geometric-errors}
 \epsilon_{-1}=1,\qquad
 \epsilon_n=i(\mu_\theta,\gamma_n)
  =|q_n\theta-p_n|>0\quad (n\ge0).
\end{equation}
The classes $[\gamma_n]$ tend to $[\mu_\theta]$ in
$\mathcal{PML}(S)$.  Thus the approximants arise from a sequence
of \emph{closed geodesics} in the marked surface, not from
postulating an abstract arithmetic sequence independent of its
Thurston boundary point.  Each nonperipheral curve class also has
a closed geodesic representative in the corresponding punctured-torus
three-manifold, since its limiting group has no accidental
parabolics; this identifies its marked homotopy class, but not its
length with $\epsilon_n$.

\begin{remark}[The intersection symbol $i$ for curves and currents]
\label{rem:intersection-pairing}
For two homotopy classes of essential closed curves $\gamma,\delta$
on the marked surface $S$, the \emph{geometric intersection number}
$i(\gamma,\delta)$ is the minimum number of transverse intersection
points among representatives of their free homotopy classes:
\[
 i(\gamma,\delta)=\min_{\gamma'\simeq\gamma,\;\delta'\simeq\delta}
       \#(\gamma'\pitchfork\delta').
\]
For distinct closed geodesic representatives on a hyperbolic surface,
the geodesics realize this minimum.  In the case of a simple curve
with itself, $i(\gamma,\gamma)=0$; self-intersecting closed curves
require their usual minimal-position interpretation.
For the once-punctured torus, primitive homology classes $(q,p)$ and
$(s,r)$ determine slopes $p/q$ and $r/s$, and
\[
 i(\gamma_{p/q},\gamma_{r/s})=\bigl|\det
 \begin{pmatrix}q&s\\p&r\end{pmatrix}\bigr|=|qr-ps|.
\]
For weighted closed geodesics, intersection extends by bilinearity:
$i(a\gamma,b\delta)=ab\,i(\gamma,\delta)$ for $a,b\ge0$.
More generally, Bonahon's intersection pairing, also denoted by $i$,
extends this operation to measured laminations and to geodesic
currents whenever the intersection integral is finite (in particular
for the currents used below). Geometrically it integrates the product
of the two invariant measures over pairs of \emph{transversely
intersecting} geodesics, modulo the deck group. Its restriction to
measured laminations is continuous, symmetric and nonnegative.
Consequently $i(\mu_\theta,\gamma_n)$ is the transverse mass of
$\gamma_n$ with respect to the measured lamination $\mu_\theta$;
it is not the hyperbolic length of $\gamma_n$.
\end{remark}

\begin{remark}[Geometric meaning of the intersection errors]\label{rem:intersection-slopes}
We explain the equality in \eqref{eq:brjuno-geometric-errors}, including
its normalization. Mark the once-punctured torus by the standard
homology basis of $\mathbb R^2/\mathbb Z^2$, with slope $p/q$
represented by the primitive vector $(q,p)$. The irrational
linear foliation of direction $(1,\theta)$ carries the invariant
transverse measure locally given by the closed one-form
$|dy-\theta\,dx|$. The corresponding measured foliation, and
hence its straightened measured geodesic lamination $\mu_\theta$,
has intersection with a primitive closed curve of class $(q,p)$
\[
 i(\mu_\theta,\gamma_{p/q})
   =\bigl|\int_{\gamma_{p/q}}(dy-\theta\,dx)\bigr|
   =|p-q\theta|.
\]
The equality with the measured-foliation intersection uses the
minimal transverse measure in the curve's isotopy class;
straightening to a measured geodesic lamination preserves the
intersection pairing. In particular the vertical class $(0,1)$,
which has slope $\infty$, has intersection one. This explains
precisely our choice $i(\mu_\theta,\gamma_{-1})=1$.

Equivalently, for primitive rational slopes $p/q$ and $r/s$,
\[
 i(\gamma_{p/q},\gamma_{r/s})=|ps-rq|.
\]
For convergents $p_m/q_m\to\theta$, the normalized rational
measured curves $q_m^{-1}\gamma_m$ have intersection one with
the vertical curve and converge in measured-lamination space to
$\mu_\theta$. Continuity of the intersection form then yields
\[
 i(\mu_\theta,\gamma_{p/q})
  =\lim_{m\to\infty}\frac{|p q_m-q p_m|}{q_m}
  =|p-q\theta|.
\]
The puncture does not change the intersection formula for these
nonperipheral essential curve classes. In particular
$\epsilon_n=|q_n\theta-p_n|$ is a geometric intersection number,
not the hyperbolic length of $\gamma_n$ in the surface or in an
ambient three-manifold.
\end{remark}

\begin{lemma}[Yoccoz weights from geometric intersections]
\label{lem:brjuno-intersections}
Define
\begin{equation}\label{eq:yoccoz-weights}
 W_n(\mu_\theta)
  :=\epsilon_{n-1}\log\frac{\epsilon_{n-1}}{\epsilon_n},
 \qquad n\ge0.
\end{equation}
Then the $W_n$ are positive and agree with the Yoccoz--Brjuno
summands
\[
 w_n(\theta)=\alpha_0\cdots\alpha_{n-1}
                    \log\frac1{\alpha_n},\qquad
 \alpha_0=\theta,\quad
 \alpha_{n+1}=\left\{\frac1{\alpha_n}\right\},
\]
with the empty product equal to $1$.  In particular,
\begin{equation}\label{eq:brjuno-geometric-series}
 \sum_{n\ge0} W_n(\mu_\theta)=\Phi(\theta),
\end{equation}
where $\Phi$ is the Brjuno function.
If $\mu_\theta$ is rescaled by $c>0$, all $W_n$ are multiplied by
$c$, so their \emph{projective} measure class is independent of the
choice of representative of $[\mu_\theta]$.
\end{lemma}
\begin{proof}
The signed errors $q_n\theta-p_n$ alternate in sign.  The
continued-fraction recursion therefore gives
$\epsilon_{n+1}=\epsilon_{n-1}-a_{n+1}\epsilon_n$.
Since $\epsilon_0/\epsilon_{-1}=\theta=\alpha_0$ and
$a_{n+1}=\lfloor1/\alpha_n\rfloor$, induction yields
\[
 \frac{\epsilon_n}{\epsilon_{n-1}}=\alpha_n,
 \qquad \epsilon_{n-1}=\prod_{j=0}^{n-1}\alpha_j.
\]
Substitution in \eqref{eq:yoccoz-weights} proves the identity.
Scaling all intersection numbers by $c$ leaves their ratios
unchanged and multiplies the prefactor by $c$.
\end{proof}

\begin{definition}[Measured geodesic laminations and Bonahon currents]\label{def:bonahon-current}
Let $S$ be an oriented hyperbolic surface with universal cover
$\widetilde S\simeq\mathbb H$. A \emph{geodesic lamination} $L\subset S$
is a closed subset that is a disjoint union of complete, simple
geodesics (its \emph{leaves}). A \emph{measured geodesic lamination}
$\mu=(L,\nu)$ is such a lamination together with a locally finite
positive Borel measure $\nu_a$ on every arc $a$ transverse to $L$,
compatible with restriction to subarcs and invariant under holonomy
(sliding transverse arcs along leaves). We take $L$ to be the support
of the transverse measure. The notation $\mathcal{ML}(S)$ denotes
the space of measured geodesic laminations.

Let
\[
 \mathcal G(\widetilde S)=
 \bigl((\partial_\infty\widetilde S)^2\setminus\Delta\bigr)
 /\bigl((x,y)\sim(y,x)\bigr)
\]
be the space of complete \emph{unoriented} geodesics in $\widetilde S$.
A \emph{positive geodesic current} in the sense of Bonahon is a
positive Radon measure on $\mathcal G(\widetilde S)$ invariant under
the action of $\pi_1(S)$. In particular, if $\gamma$ is a primitive
closed geodesic and $\widetilde\gamma$ is one lift, its associated
\emph{counting current} is
\[
 [\gamma]=\sum_{g\in\pi_1(S)/\operatorname{Stab}(\widetilde\gamma)}
       \delta_{g\widetilde\gamma},
\]
where $\delta_\ell$ is the Dirac mass at the unoriented geodesic
$\ell$. This sum is locally finite and is independent of the chosen
lift. For a closed geodesic traversed $k$ times the current is
$k[\gamma]$. Thus writing $\gamma$ as a current below means
$[\gamma]$, \emph{not} the Dirac mass at a point of $S$.

A measured geodesic lamination $\mu=(L,\nu)$ likewise determines a
current: after lifting $L$ and $\nu$ to $\widetilde S$, the transverse
measures give a $\pi_1(S)$-invariant measure on the space of lifted
leaves (equivalently, the measure of the leaves meeting a transverse
arc equals its $\nu$-mass). This embeds $\mathcal{ML}(S)$ into the
space of geodesic currents. Bonahon's intersection pairing $i$
extends the geometric intersection number of closed curves; for a
measured lamination $i(\mu,\mu)=0$. In particular, a positive sum of
the currents of two transversely intersecting simple closed geodesics
is \emph{not} a measured lamination. We use currents on the
\emph{marked virtual end surface}, not measures on $\mathcal{PML}(S)$
or three-dimensional geodesic lengths \cite{BonahonCurrents}.
\end{definition}

\begin{theorem}[Brjuno-weighted geodesic currents on the virtual end surface]
\label{thm:brjuno-projective}
Fix a complete finite-area marked hyperbolic metric $h_0$ on
$S=S_{1,1}$.  Regard a simple closed geodesic as its associated
positive geodesic current on $S$, and put
\[
 C_n=\frac{\gamma_n}{\ell_{h_0}(\gamma_n)},\qquad
 C_\theta=\frac{\mu_\theta}{\ell_{h_0}(\mu_\theta)}.
\]
The measured lamination $\mu_\theta$ is viewed here as a geodesic
current.  Define a positive current from the closed-geodesic
approximants by
\begin{equation}\label{eq:brjuno-lamination-measure}
 \mathcal C_{\theta,N}
   =\frac{\displaystyle\sum_{n=0}^{N} W_n(\mu_\theta)C_n}
          {\displaystyle\sum_{n=0}^{N}W_n(\mu_\theta)}.
\end{equation}
Then the currents $\mathcal C_{\theta,N}$ converge in the weak-$*$
topology of geodesic currents, with the following alternatives.
\begin{enumerate}
\item If $\Phi(\theta)<\infty$, then
\begin{equation}\label{eq:brjuno-limit-atomic}
 \mathcal C_{\theta,N}\longrightarrow
 \mathcal C_{\theta}^{\mathrm B}
  :=\frac{1}{\Phi(\theta)}
       \sum_{n\geq0}W_n(\mu_\theta)C_n.
\end{equation}
The limiting current has positive closed-geodesic components on
intersecting rational curves and is \emph{not} a measured lamination.
\item If $\Phi(\theta)=\infty$, then
\begin{equation}\label{eq:brjuno-limit-dirac}
 \mathcal C_{\theta,N}\longrightarrow C_\theta.
\end{equation}
This limit is the current of the uniquely ergodic, non-atomic
transversely measured irrational lamination $\ell_\theta$.
\end{enumerate}
Consequently, \emph{for this specifically constructed family of
geodesic currents}, the projective limiting current belongs to
$\mathcal{ML}(S)$ if and only if $\Phi(\theta)=\infty$.
Under the normalized quadratic-multiplier correspondence
\[
 P_\theta(w)=e^{2\pi i\theta}w+w^2,
\]
the limiting current is a measured, uniquely ergodic, non-atomic
lamination exactly in the Cremer case; in the Siegel case it retains
intersecting periodic-geodesic components.
\end{theorem}
\begin{proof}
In the punctured torus, $[\gamma_n]\to[\mu_\theta]$ in
$\mathcal{PML}(S)$.  The hyperbolic length functional
$\ell_{h_0}$ is positive and continuous on nonzero measured
laminations, so the associated normalized currents satisfy
$C_n\to C_\theta$.  In particular, the values of the $C_n$ on
every compactly supported continuous test function on the space of
unoriented geodesics are bounded.

If $\Phi(\theta)<\infty$, the series in
\eqref{eq:brjuno-limit-atomic} therefore converges weakly, and
the normalized partial sums converge to it.  Each $W_n$ is
positive.  The first two simple curves $\gamma_0$ and $\gamma_1$
are Farey neighbours and satisfy
$i(\gamma_0,\gamma_1)=1$.
Thus the support of $\mathcal C_\theta^{\mathrm B}$ contains
transversely intersecting geodesics, impossible for a measured
geodesic lamination.

If $\Phi(\theta)=\infty$, the weighted-average principle applied
to the convergent sequence $C_n\to C_\theta$ gives
$\mathcal C_{\theta,N}\to C_\theta$: for any continuous
compactly supported test function, split the weighted sum into a
fixed finite initial part and a tail converging uniformly to the
value on $C_\theta$.  The initial part has vanishing relative
weight.  The irrational lamination of the once-punctured torus
is minimal, uniquely ergodic and has no closed leaves; its
transverse measure is non-atomic.  This proves the geometric
alternative.  Lemma~\ref{lem:brjuno-intersections} and the deep result of Yoccoz on 
quadratic Brjuno--Yoccoz criterion
\cite{BuffCheritatAnnals,BuffCheritatYoccoz}
give the asserted Siegel--Cremer correspondence. Note that the first item of this theorem is true by the general sufficiency Brjuno result.
\end{proof}

\subsection{The Cremer current and formal linearizing coefficients}
\label{sec:cremer-current-formal}
The following reconstruction is a statement about the \emph{marked}
current and the formal germ of the normalized quadratic polynomial.
It does not identify a geodesic current with a spectral measure of the
formal linearization, nor assert any criterion for local connectivity
of Julia sets of general rational maps.

\begin{proposition}[Formal linearization reconstructed from the marked Cremer current]
\label{prop:cremer-current-formal}
Let $\theta\in(0,1)\setminus\mathbb Q$ with $\Phi(\theta)=\infty$ and let
$S=S_{1,1}$ have a fixed homology marking.  Write $\gamma_{-1}$
for the vertical class $(0,1)$ and $\gamma_0$ for the horizontal
class $(1,0)$.  Let $\mu_\theta$ be the transverse measured lamination
of slope $\theta$, represented in flat marked coordinates by
$|dy-\theta\,dx|$, and let
$C_\theta=\mu_\theta/\ell_{h_0}(\mu_\theta)$.
Then the limiting current of Theorem~\ref{thm:brjuno-projective}
determines the rotation angle by
\begin{equation}\label{eq:cremer-theta-current}
 \theta=\frac{i(C_\theta,\gamma_0)}{i(C_\theta,\gamma_{-1})}.
\end{equation}
Consequently it uniquely determines the coefficients of the formal
series $H_\theta(w)=\sum_{m\ge1}h_mw^m$, $h_1=1$, satisfying
\[
 P_\theta\circ H_\theta=H_\theta\circ(\lambda\,\cdot),
 \qquad P_\theta(z)=\lambda z+z^2,
 \qquad\lambda=e^{2\pi i\theta},
\]
by the recursion
\begin{equation}\label{eq:cremer-formal-recursion}
 h_m=\frac{\sum_{j=1}^{m-1}h_jh_{m-j}}{\lambda^m-\lambda},
 \qquad m\ge2.
\end{equation}
For the convergent denominators $q_n$ of $\theta$,
\begin{equation}\label{eq:cremer-geometric-resonances}
 |\lambda^{q_n+1}-\lambda|
 =2\left|\sin\bigl(\pi i(\mu_\theta,\gamma_n)\bigr)\right|,
\end{equation}
where the normalization of $\mu_\theta$ in the statement is essential.
The series $H_\theta$ has radius of convergence zero for this
normalized quadratic Cremer germ.
\end{proposition}
\begin{proof}
In the chosen marking, the geometric intersection of the measured
foliation $|dy-\theta\,dx|$ with the horizontal and vertical classes
is respectively $\theta$ and $1$.  Scaling by the positive number
$\ell_{h_0}(\mu_\theta)^{-1}$ cancels in their ratio, proving
\eqref{eq:cremer-theta-current}.  Since $\theta$ is irrational,
$\lambda^{m-1}\ne1$ for every $m\ge2$.  Comparing coefficients of
$w^m$ in $\lambda H_\theta+H_\theta^2=H_\theta(\lambda w)$
therefore determines every $h_m$ inductively and gives
\eqref{eq:cremer-formal-recursion}.  For the curve of class
$(q_n,p_n)$, the marked transverse measure is
$i(\mu_\theta,\gamma_n)=|q_n\theta-p_n|$.  As $p_n$ is an integer,
\eqref{eq:cremer-geometric-resonances} follows from the sine identity.
Finally, the Brjuno--Yoccoz criterion for the normalized quadratic
family states that $\Phi(\theta)=\infty$ precludes analytic
linearization.  Were $H_\theta$ convergent on a neighborhood of
zero, its derivative $H_\theta'(0)=1$ would make it a local
holomorphic conjugacy, a contradiction.  Thus its radius is zero.
\end{proof}
\begin{remark}[What is, and is not, encoded]
The reconstruction of the individual $h_m$ uses the marked rotation
angle extracted from $C_\theta$ and the prescribed \emph{quadratic}
nonlinearity.  The current alone does not determine coefficients for
arbitrary rational germs with the same multiplier, and no termwise
formula expressing $h_m$ as the mass of an atom is asserted.  In the
Cremer case $C_\theta$ itself is a non-atomic measured lamination;
the finite currents $\mathcal C_{\theta,N}$ need not be laminations.
\end{remark}

\subsection{The Siegel current and the Taylor coefficients of the linearizing map}
\label{sec:siegel-current-linearization}
The coefficients of the Brjuno current also admit a precise interpretation
through the small divisors of the quadratic linearization equation.
This is a relation between the \emph{arithmetic factors} occurring in the
Taylor recursion, not a termwise equality between the mass of a closed
geodesic and a Taylor coefficient.

\begin{proposition}[Convergent denominators in the linearization recursion]
\label{prop:siegel-linearization-denominators}
Assume $\Phi(\theta)<\infty$ and write
$\lambda=e^{2\pi i\theta}$.  Let
\[
 P_\theta(z)=\lambda z+z^2,\qquad
 H_\theta(w)=w+\sum_{m\ge2}h_m(\theta)w^m,
 \quad P_\theta\circ H_\theta=H_\theta\circ(\lambda\,\cdot).
\]
Then the normalized holomorphic linearization satisfies $h_1=1$ and
\begin{equation}\label{eq:siegel-recursion}
 (\lambda^m-\lambda)h_m
   =\sum_{j=1}^{m-1}h_jh_{m-j},\qquad m\ge2.
\end{equation}
For the convergent denominator $q_n$, the divisor in the
recursion for $h_{q_n+1}$ has modulus
\begin{equation}\label{eq:siegel-resonant-divisor}
 |\lambda^{q_n+1}-\lambda|
  =|e^{2\pi i q_n\theta}-1|
  =2|\sin(\pi\epsilon_n)|,
  \qquad \epsilon_n=|q_n\theta-p_n|.
\end{equation}
Consequently, for every sufficiently large $n$ (so that
$\epsilon_n<\tfrac12$),
\[
 \epsilon_n=\frac1\pi\arcsin
 \left(\frac{|\lambda^{q_n+1}-\lambda|}{2}\right).
\]
In particular, for all sufficiently large $n$, the Brjuno
weights $W_n=\epsilon_{n-1}\log(\epsilon_{n-1}/\epsilon_n)$
are recovered exactly from two consecutive resonant divisor
\emph{moduli} in the recursion~\eqref{eq:siegel-recursion}.
The coefficient of the closed-geodesic current $C_n$ in the
normalized Siegel current is
$W_n/\Phi(\theta)$.
\end{proposition}
\begin{proof}
Expanding the identity
$\lambda H_\theta(w)+H_\theta(w)^2=H_\theta(\lambda w)$
and comparing coefficients of $w^m$ gives
\eqref{eq:siegel-recursion}.  For $m=q_n+1$, use
$|\lambda|=1$ and the integer $p_n$ to obtain
\eqref{eq:siegel-resonant-divisor}.  The inverse-sine formula
follows from $0<\epsilon_n<\tfrac12$ for sufficiently large $n$.
Inserting it for $n-1$ and $n$ into the definition of $W_n$
proves the assertion.
\end{proof}

\begin{remark}[No termwise equality with Taylor coefficients]
The numerator in~\eqref{eq:siegel-recursion} is a nonlinear sum
of products of earlier $h_j$.  Thus the proposition does \emph{not}
assert that $W_n$ equals $|h_{q_n+1}|$, its logarithm, or any
universal scalar multiple of it: cancellations may occur.
Rather, the current masses measure the arithmetic size of the
small divisors which the Taylor coefficients must confront.
\end{remark}

There is also a global analytic link.  Let $r(\theta)>0$ be the
conformal radius of the Siegel disk of $P_\theta$.  The normalized
linearization $H_\theta$ is univalent on $|w|<r(\theta)$,
so, for every $0<s<r(\theta)$, Cauchy's estimate gives
\[
 |h_m|\le \frac{\max_{|w|=s}|H_\theta(w)|}{s^m},
 \qquad
 \limsup_{m\to\infty}|h_m|^{1/m}\le\frac1{r(\theta)}.
\]
The Buff--Ch\'eritat theorem states that
$\Upsilon(\theta)=\Phi(\theta)+\log r(\theta)$
extends continuously as a bounded function of the angle
\cite{BuffCheritatAnnals}. Hence, with a universal constant $K$,
\begin{equation}\label{eq:siegel-coefficient-brjuno-bound}
 \log\left(\limsup_{m\to\infty}|h_m|^{1/m}\right)
 \le \Phi(\theta)+K,
\end{equation}
with the usual interpretation if the limsup vanishes.
Since $\Phi(\theta)=\sum_nW_n$, the total unnormalized atomic
weight controls this upper exponential growth bound, up to a
universal additive correction.  This is a rigorous link with the
analytic linearization, but it is \emph{not} a coefficient-by-coefficient
formula for the geodesic current.

\begin{remark}[Why currents, rather than Dirac measures on lamination space]
The Dirac probability $\delta_{[\mu_\theta]}$ on
$\mathcal{PML}(S)$ is \emph{atomic}, even though $\mu_\theta$
is a non-atomic, ergodic transverse measure on the virtual
surface $S$.  These are different measures on different spaces.
Theorem~\ref{thm:brjuno-projective} places both cases in the
space of geodesic currents on $S$, where the contrast between a
mixture of intersecting closed geodesics and an ergodic measured
ending lamination is geometrically meaningful
\cite{BonahonCurrents}.
\end{remark}

\begin{proposition}[Recovering the weights from Thurston length spectra]
\label{prop:thurston-length-brjuno}
Let $Y_t\in\Teich(S)$ be any marked path converging to
$[\mu_\theta]$ in Thurston's compactification, and write
$L_t(\gamma)$ for the hyperbolic length of the geodesic
representative of $\gamma$ on $Y_t$.  Then, for every fixed $n$,
\begin{equation}\label{eq:thurston-length-ratio}
 \epsilon_n=\lim_{t\to\infty}
  \frac{L_t(\gamma_n)}{L_t(\gamma_{-1})},
\end{equation}
and, in particular,
\begin{equation}\label{eq:geometric-brjuno-weight}
 W_n(\mu_\theta)=\lim_{t\to\infty}
 \frac{L_t(\gamma_{n-1})}{L_t(\gamma_{-1})}
 \log\frac{L_t(\gamma_{n-1})}{L_t(\gamma_n)}.
\end{equation}
Consequently the limiting geodesic current of
Theorem~\ref{thm:brjuno-projective} can be reconstructed by:
\emph{(i)} taking normalized length limits in Thurston's
compactification for each marked simple closed geodesic;
\emph{(ii)} forming the weights in
\eqref{eq:geometric-brjuno-weight}; and
\emph{(iii)} normalizing the finite partial sums before letting
$N\to\infty$.  The order of these two limits is part of the
construction; no uniform interchange is asserted.
\end{proposition}
\begin{proof}
By the length-spectrum definition of Thurston's compactification,
there are positive scalars $r_t$ such that
$r_tL_t(\gamma)\to i(\mu_\theta,\gamma)$ for every marked
simple closed curve $\gamma$.  Since
$i(\mu_\theta,\gamma_{-1})=1>0$, division gives
\eqref{eq:thurston-length-ratio}.  Inserting these ratios in
\eqref{eq:yoccoz-weights} and using continuity of the logarithm
on positive arguments proves \eqref{eq:geometric-brjuno-weight}.
\end{proof}

\begin{corollary}[Intrinsic lengths on marked surfaces exiting the end]
\label{cor:pleated-virtual-end}
Let $N=\mathbb H^3/\Gamma_{X,\theta}$ have a simply degenerate
end $E\simeq S\times[0,\infty)$ with ending lamination
$\ell_\theta$.  Suppose that $p_t:(S,h_t)\to N$ are marked
pleated (or simplicial hyperbolic) surfaces exiting $E$, and
assume that their \emph{induced marked metrics} satisfy
$[h_t]\to[\mu_\theta]$ in Thurston's compactification.
Then each Brjuno--Yoccoz weight is recovered from intrinsic
lengths on these virtual level surfaces:
\begin{equation}\label{eq:pleated-end-brjuno-weight}
 W_n(\mu_\theta)=\lim_{t\to\infty}
 \frac{\ell_{h_t}(\gamma_{n-1})}{\ell_{h_t}(\gamma_{-1})}
 \log\frac{\ell_{h_t}(\gamma_{n-1})}
               {\ell_{h_t}(\gamma_n)}.
\end{equation}
In particular, the limit current of
Theorem~\ref{thm:brjuno-projective} can be recovered from the
marked ending invariant and its sequence of rational approximants.
This does not assert an analogous formula using the translation
lengths of the three-dimensional closed geodesics in $N$.
\end{corollary}
\begin{proof}
The induced metrics $h_t$ determine a path in $\Teich(S)$,
and the stated convergence hypothesis is precisely that of
Proposition~\ref{prop:thurston-length-brjuno}.  Apply
\eqref{eq:geometric-brjuno-weight} with $Y_t=(S,h_t)$.
The approximation currents are built on the fixed marked surface
$S$, which is the reference or ``virtual'' surface for the end.
\end{proof}

\begin{corollary}[What the marked Bers-boundary group determines]
\label{cor:brjuno-bers-recovery}
For the punctured torus and fixed $X$, the marked Kleinian group
$\Gamma_{X,\theta}=\mathcal E_X([\mu_\theta])$ determines the
Thurston ending invariant, its Farey approximating curve classes,
its projective intersection data, and hence the projective limiting
geodesic current in Theorem~\ref{thm:brjuno-projective}.  Under the additional
\emph{quadratic multiplier identification} it determines the
Siegel--Cremer type of $P_\theta$.  In the Siegel case, Buff--Ch\'eritat's
continuous correction $\Upsilon$ further gives its conformal
radius in the normalized coordinate:
\begin{equation}\label{eq:brjuno-radius}
 r(\theta)=\exp\bigl(\Upsilon(\theta)-\Phi(\theta)\bigr),
 \qquad \Upsilon(\theta)=\Phi(\theta)+\log r(\theta)
 \quad\cite{BuffCheritatAnnals}.
\end{equation}
\end{corollary}

\begin{remark}[Two types of geometric reconstruction]
The data $[\mu_\theta]$ are intrinsic to the \emph{marked ending
invariant}, and the Farey curves can be represented by closed
geodesics in $\HH^3/\Gamma_{X,\theta}$.  The intersection numbers
are reconstructed using the Thurston boundary, equivalently
through the \emph{normalized two-dimensional length spectra}
in \eqref{eq:thurston-length-ratio}.  Neither the equality
$W_n=L_{\HH^3/\Gamma}(\gamma_n)$ nor a direct unnormalized
three-dimensional length formula has been proved here.
Thus the correspondence is geometric in the precise sense of the
Thurston--Bers compactifications and marked end invariants;
the weights define an \emph{arithmetic decoration} of a
geodesic-current construction, not a bending measure or a canonical
transverse measure of the end.
The result is particular to the uniquely ergodic lamination
boundary of the once-punctured torus; for a more complicated
surface, an unmeasured ending lamination need not determine a
projective transverse-measure class.  The results of
Avila--Buff--Ch\'eritat show that fine boundary regularity of
Siegel disks is not captured by this dichotomy
\cite{AvilaBuffCheritat,AvilaBuffCheritatEverywhere}.
\end{remark}

\begin{remark}[An explicit dynamical ray]
For the quadratic family
$f_c(z)=z^2+c$ and each irrational $\theta\in(0,1)$ the path
\[
 \tau(t)=\theta+ie^{-2t},\qquad
 \lambda(t)=e^{2\pi i\tau(t)},\qquad
 c(t)=\frac{\lambda(t)}2-\frac{\lambda(t)^2}{4}
\]
lies in the attracting main cardioid for every finite $t$.  The
regular attracting grand-orbit quotient, with its critical orbit
removed, is the marked once-punctured torus of periods
$(1,\tau(t))$.  Its Thurston endpoint is $[\mu_\theta]$, and
Proposition~\ref{prop:thurston-bers-punctured} supplies the
\emph{corresponding} fixed-$X$ Bers boundary group.  This
constructs the marked Thurston--Bers correspondence for the
selected quadratic path.
\end{remark}

\subsection{Riemannian geometry of dynamical Teichm\"uller-curve bundles}
\label{sec:riemannian-dynamical-bundles}
The marked surface bundles obtained above have a Riemannian geometry
which is useful even when no Kleinian limit has been identified.
The work of Guo--Gupta--Huang \cite{GuoGuptaHuang} studies the
universal Teichm\"uller curve for \emph{closed} surfaces of genus
$g>1$, and in particular its restriction to a Weil--Petersson
geodesic.  This is the same type of pullback construction as
$\gamma^*\mathfrak C(S)$, although our dynamically obtained quotient
surfaces are usually punctured tori, and the dynamically realized
path need not be a Weil--Petersson geodesic.  Thus the curvature
formulas of \cite{GuoGuptaHuang} are a comparison model, not a theorem
already established for the dynamical punctured-torus family.

For clarity, let $\gamma:I\to\Teich(S)$ be a sufficiently smooth
marked path and suppose that we have a smooth identification of its
surface bundle with $S\times I$, together with a smooth path $g_t$
of complete hyperbolic metrics on $S$ representing $\gamma(t)$.
Give $S\times I$ the orthogonal Riemannian metric
\begin{equation}\label{eq:riemannian-curve-metric}
 G=g_t+dt^2.
\end{equation}
The metric $G$ is \emph{not} a priori the metric of a hyperbolic
three-manifold.  The elementary variation formula supplies the
following criterion, independent of any identification with a
Kleinian group.

\begin{proposition}[Minimal-fiber criterion for a realized marked path]
\label{prop:minimal-fiber-criterion}
Suppose the marked quotient family along $\gamma$ admits the
smooth hyperbolic representatives and the orthogonal
trivialization just described.  If
\begin{equation}\label{eq:tracefree-variation}
 \operatorname{tr}_{g_t}(\dot g_t)=0
 \quad\text{on }S\quad\text{for every }t\in I,
\end{equation}
then every fiber $S\times\{t\}$ is a minimal surface in
$(S\times I,G)$.  With a choice of unit normal $\partial_t$,
its second fundamental form is
\begin{equation}\label{eq:second-fundamental-variation}
 \mathrm{II}_t=\tfrac12\dot g_t.
\end{equation}
\end{proposition}
\begin{proof}
In the product coordinates of \eqref{eq:riemannian-curve-metric},
$G_{it}=0$, $G_{tt}=1$, and the unit normal is $\partial_t$.
The Koszul formula, or equivalently the Christoffel symbols of
$G$, gives
$G(\nabla_X\partial_t,Y)=\frac12\dot g_t(X,Y)$
for vectors $X,Y$ tangent to a fiber.  Consequently the scalar
mean curvature with the convention $H=\frac12\operatorname{tr}
\mathrm{II}$ is
$H_t=\frac14\operatorname{tr}_{g_t}(\dot g_t)$.
The hypothesis \eqref{eq:tracefree-variation} implies $H_t=0$.
\end{proof}

Condition \eqref{eq:tracefree-variation} is an \emph{assumption on
the chosen representatives and horizontal gauge}; it does not follow
from hyperbolicity of the individual fibers, from the holomorphic
classifying map $\eta$, or from a mere topological trivialization.
For the closed-surface Weil--Petersson setting, Guo--Gupta--Huang
construct a metric with minimal hyperbolic fibers, and calculate
sectional curvatures at a reference fiber in terms of its harmonic
Beltrami tangent $\mu$ and the resolvent
$D=-2(\Delta_{g_0}-2)^{-1}$.  In their normalization,
\begin{equation}\label{eq:ggh-curvatures}
 K_{xy}=-1+|\mu|^2,\qquad
 K_{xt}=K_{yt}=-D(|\mu|^2).
\end{equation}
These are \emph{ambient sectional} curvatures of their chosen
three-dimensional metric, rather than the intrinsic Gaussian
curvature $-1$ of each fiber.  We make no claim that
\eqref{eq:ggh-curvatures} holds unchanged on a noncompact surface:
for punctured tori the harmonic representatives, resolvent and
boundary behavior of the metric require cusp estimates.

There is also a sharp obstruction to identifying the two
three-dimensional metrics.  If an immersed surface is minimal in
a three-manifold of constant sectional curvature $-1$, with
principal curvatures $\kappa$ and $-\kappa$, the Gauss equation says
\begin{equation}\label{eq:gauss-minimal-obstruction}
 K_{\mathrm{intr}}=-1+\det B=-1-\kappa^2.
\end{equation}
Thus a \emph{minimal} immersed surface that is intrinsically
hyperbolic of curvature exactly $-1$ in a hyperbolic
three-manifold must be totally geodesic.  Nontrivial minimal
hyperbolic fibers in the sense of \cite{GuoGuptaHuang} therefore
cannot simply be declared to be the level surfaces of the
constant-curvature Kleinian metric.  Their Riemannian construction
and our Bers-boundary realization solve different geometric tasks.

\section{Quadratic geodesic orbit manifolds and boundary mating balls}
\label{sec:quadratic-geodesic-mating}
We now give a self-contained quadratic realization of the preceding
Bers and grand-orbit constructions, together with a second,
independent three-dimensional quotient. The first construction removes
critical grand orbits and takes dynamical orbit surfaces; the second
retains the branched fiber maps and collapses the external-angle
foliation of a filled-Julia disk bundle. Only the latter has a natural
ball topology. These are distinct quotient equivalence relations, and
neither alone specifies a hyperbolic metric on a three-manifold.

\subsection{The real cardioid ray and its two parameter metrics}
Consider
\begin{equation}\label{eq:qgeo-family}
 I=[\tfrac18,\tfrac14],\qquad f_t(z)=z^2+t,\qquad
 F(t,z)=(t,f_t(z)),\quad (t,z)\in I\times\CC.
\end{equation}
This is a proper fiber-preserving topological branched covering of degree
$2$, with branch arc $I\times\{0\}$ and critical-value arc
$\{(t,t):t\in I\}$.  The attracting fixed point for $t<1/4$ and its
multiplier are
\begin{equation}\label{eq:qgeo-multiplier}
 a_t=\frac{1-\sqrt{1-4t}}2,\qquad
 \lambda_t=2a_t=1-\sqrt{1-4t},\qquad
 t=\frac{\lambda_t}{2}-\frac{\lambda_t^2}{4}.
\end{equation}
Thus the main cardioid is biholomorphic to $\DD$ through the
multiplier coordinate, while its punctured cardioid has universal
cover $\HH\to\DD^*$, $\lambda=e^{2\pi i\tau}$.

For $1/8\le\epsilon<1/4$ put $I_\epsilon=[\epsilon,1/4)$.
The real multiplier interval $[\lambda_\epsilon,1)$ is a radial
hyperbolic geodesic in the \emph{unpunctured} multiplier disk. Its
marked lift in the universal cover of the punctured cardioid is
\begin{equation}\label{eq:qgeo-tau}
 \tau(t)=\frac{\log\lambda_t}{2\pi i}
         =\frac{i}{2\pi}\log\frac1{\lambda_t}\in\HH,
 \qquad \tau(t)\longrightarrow0
 \quad (t\nearrow1/4).
\end{equation}
This is a vertical Teichm\"uller geodesic for the \emph{marked}
once-punctured torus with modulus $\tau(t)$. It is not an assertion
that every geodesic in the unpunctured cardioid lifts to a geodesic
for the punctured-cardioid metric.

\subsection{A one-sided Julia family and a conditional disk bundle}
Let $K_t=K(f_t)$ and $J_t=\partial K_t$.  The real approach to the
parabolic cusp is a special one: the Julia sets $J_t$ converge to
$J_{1/4}$ as $t\nearrow1/4$ in Hausdorff topology, by the
horocyclic parabolic convergence theorem (see
\cite{McMullenConvergence}, and compare \cite{Douady,Milnor}).
Here the multipliers satisfy $\lambda_t\nearrow1$ along the real
radius; the corresponding parabolic approach satisfies the required
horocyclic condition. This fact does not hold for arbitrary complex
approaches to the parabolic parameter. Therefore the relative global Julia set is exactly
\begin{equation}\label{eq:qgeo-relative-julia}
 \mathcal J_I=\overline{\bigcup_{t\in I}\{t\}\times J_t}^{\,I\times\CC}
      =\bigcup_{t\in I}\{t\}\times J_t.
\end{equation}
This conclusion must \emph{not} be extended to arbitrary complex
approaches to $1/4$: parabolic implosion makes the parameter-family
closure larger.  On the present real ray the complementary regions
are the interior filled-Julia and escaping sets,
\[
 X_{\mathrm{att}}=\bigcup_{t\in I}\{t\}\times\operatorname{int}K_t,
 \qquad
 X_{\infty}=\{(t,z):f_t^n(z)\longrightarrow\infty\}.
\]
In particular the filled-Julia bundle is
$B_I=\bigcup_{t\in I}\{t\}\times K_t$.

For this fixed real interval, the needed continuous trivialization is
part of the geometry of the Jordan-boundary family, rather than an
additional hypothesis.
\begin{proposition}[Disk trivialization on the fixed real interval]
\label{def:qgeo-trivialization}
The family $B_I=\bigcup_{t\in I}\{t\}\times K_t$ admits a
fiber-preserving homeomorphism
\begin{equation}\label{eq:qgeo-Psi}
 \Psi:I\times\overline\DD\xrightarrow{\sim}B_I,
 \qquad\Psi(t,z)=(t,\psi_t(z)),
\end{equation}
whose boundary restriction is the external-angle parametrization
$h_t:S^1\to J_t$. In particular, $B_I$ is a closed topological
three-ball with caps $K_{1/8}$ and $K_{1/4}$.
\end{proposition}
\begin{proof}
On the open hyperbolic parameter interval the angle markings vary
continuously. For the chosen real approach to the cusp, the
Carath\'eodory boundary parametrizations converge to the Jordan
parametrization at $t=1/4$; the limiting boundary map is injective.
Thus $t\mapsto h_t$ is a continuous path of Jordan embeddings.
The parametrized Schoenflies/isotopy-extension theorem extends this
path of boundary embeddings to a continuous family of disk
homeomorphisms. No uniform quasiconformal dilatation is asserted.
\end{proof}

The boundary arcs $L_\zeta=\{\Psi(t,\zeta):t\in I\}$ satisfy
$F(L_\zeta)=L_{\zeta^2}$ by external-angle semiconjugacy. The
separate foliation quotient contracts the entire side-annulus leaves.

\subsection{The regular grand-orbit quotient}
The ambient skew product has a branch arc $I\times\{0\}$.
Deleting the relative closure of its critical grand orbit leaves,
when nonempty, a completely invariant unbranched degree-two covering:
this follows directly from openness and properness of the fibered
polynomial map. This standard regularization must not be confused
with the much more informative \emph{grand-orbit surface quotient}
constructed below; the superattracting center is outside the fixed interval $I$.
For the surface-bundle construction we exclude the parabolic endpoint and work over
$I_\epsilon=[\epsilon,1/4)$; the closure defining the regular set
over this half-open interval is taken \emph{relative to that interval}.
It need not agree with restriction of the closure taken over $I$.
For $1/8\le t<1/4$ let $U_t=\operatorname{int}K_t$, with attracting fixed
point $a_t$ and critical point $0\in U_t$.  Remove the attracting
fixed point's grand orbit and the critical grand orbit, as in
Theorem~\ref{thm:completion-quotient}.  Denote the resulting regular
set by $V_t$. The theorem gives a holomorphic, open map
\begin{equation}\label{eq:qgeo-quotient}
 q_t:V_t\longrightarrow S_t=V_t/\!\sim_{\mathrm{GO}}
       \ \cong\ E_{\lambda_t}\setminus\{p_t\},
 \quad E_{\lambda_t}=\CC^*/\lambda_t^{\mathbb Z}.
\end{equation}
The single puncture records the critical grand orbit. Indeed, the
quadratic attracting basin has a single critical point, which is
neither on nor eventually on its attracting fixed point for
$1/8\le t<1/4$. As in \eqref{eq:qgeo-tau},
\begin{equation}\label{eq:qgeo-puncttorus}
 S_t\cong\left(\CC/(\mathbb Z+\tau(t)\mathbb Z)\right)
                          \setminus\{p_t\},
 \qquad \tfrac18\le t<\tfrac14.
\end{equation}
The punctured surfaces are therefore of type $(1,1)$.
The ordered lattice periods are $(1,\tau(t))$: in the rectangular
fundamental domain, the shrinking cycle is the segment joining the
horizontal sides, not the horizontal period-$1$ cycle. This
specifies the pinching curve without appealing to a change of
unmarked complex structure.

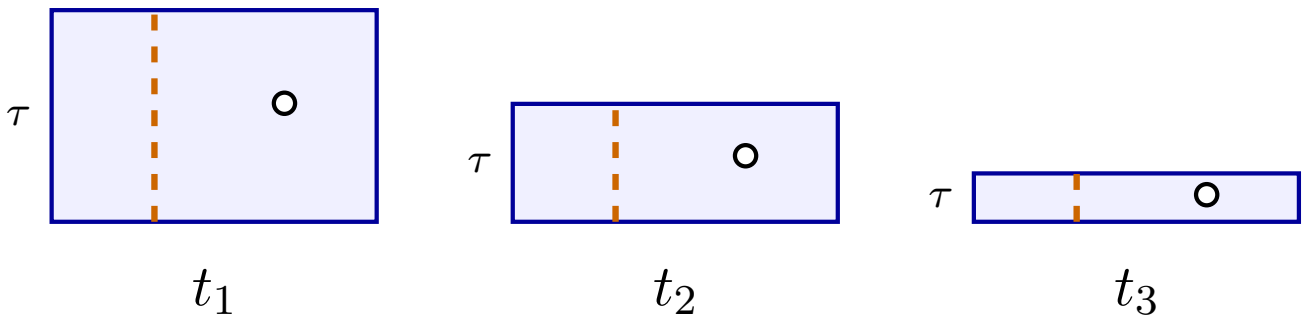
\begin{figure}[H]\centering
\begin{tikzpicture}[x=1cm,y=1cm,>=Stealth]
\foreach \offset/\height/\label in {0/1.4/t_1,3.05/.78/t_2,6.1/.32/t_3}{
  \begin{scope}[shift={(\offset,0)}]
    \fill[blue!6] (0,0) rectangle (2.15,\height);
    \draw[blue!60!black,thick] (0,0) rectangle (2.15,\height);
    \draw[orange!80!black,very thick,dashed] (.68,0)--(.68,\height);
    \draw[fill=white,thick] (1.54,.56*\height) circle (2pt);
    \node[below] at (1.08,-.18) {$\label$};
    \node[left,font=\scriptsize] at (0,\height/2) {$\tau$};
  \end{scope}
}
\node[align=center,below] at (4.11,-.56)
 {Opposite edges identified; dashed $\tau$-cycle pinches,\quad
  white disk = deleted critical-orbit point};
\end{tikzpicture}
\caption{The degeneration of the \emph{marked} quotient tori
along the real cardioid ray $t_1<t_2<t_3\nearrow1/4$.
The horizontal scale is fixed while $\Im\tau(t)\searrow0$.
This replaces an unmarked schematic pinching picture for the
purpose of identifying the curve.}
\label{fig:qgeo-marked-rectangles}
\end{figure}

For $1/8\le\epsilon<1/4$ write $\mathcal N_\epsilon$ for the
fiberwise grand-orbit quotient over $[\epsilon,1/4)$. The marked
family of punctured-torus quotients is obtained by restricting
Theorem~\ref{thm:completion-family}. The base interval is
contractible and the smooth surface bundle is therefore
$S_{1,1}\times[\epsilon,1/4)$; this fact supplies no canonical
hyperbolic three-dimensional metric. A geometric completion at
the cusp is not a consequence of the smooth product topology.

At $t=1/4$ the Koenigs
coordinate ceases to exist. An attracting Fatou coordinate instead
models a suitable regular parabolic orbit quotient by translation,
\[
 w\longmapsto w+1,\qquad
 \CC/\mathbb Z\cong\CC^*.
\]
If this global cylinder model extends over the chosen regular
parabolic basin with just one marked critical grand orbit removed,
its punctured quotient is
$\CC^*\setminus\{p\}\cong\PP\setminus\{0,1,\infty\}$.
The existence and topology of this \emph{endpoint extension} are
separate from the regular attracting quotients on $[\epsilon,1/4)$.

\subsection{A rational cusp on the boundary of a Bers slice}
The limit $\tau(t)\to0$ is a rational, \emph{pinching} direction in
$T_{1,1}\cong\HH$.  Under the modular coordinate
$\tau'=-1/\tau$ it tends to $i\infty$ and an essential closed
curve is pinched. The stable normalization of the resulting nodal
punctured torus is a thrice-punctured sphere $S_{0,3}$.
This is not a minimal filling ending lamination.

Fix $X\in T_{1,1}$ and consider the marked quasifuchsian groups
$\Gamma_t=Q(X,S_t)$ in the Bers slice $\mathcal B_X$ introduced in
Section~\ref{sec:bers-boundary-rays}.  Standard Bers compactness
permits algebraically convergent subsequences. For the appropriate
geometrically finite rank-one cusp limit (with the pinched curve
parabolic, the original puncture remaining peripheral and no
additional degeneration), its conformal boundary has the two
components
\begin{equation}\label{eq:qgeo-cusp-boundary}
 \Omega(\Gamma_*)/\Gamma_*\ \cong\ X\ \sqcup\ S_{0,3}.
\end{equation}
These are the boundary \emph{conformal structures} of a hyperbolic
three-manifold $(\HH^3\cup\Omega(\Gamma_*))/\Gamma_*$.
The classification of the punctured-torus groups and their end
invariants is treated in \cite{MinskyPT}; Bers simultaneous
uniformization is \cite{BersSim}.

\begin{question}[Realization of the total orbit manifold]
\label{q:qgeo-hyperbolic}
Does the bundle $\mathcal N_\epsilon$ admit a natural geometric
completion homeomorphic, with the required markings and peripheral
structure, to a specified submanifold of
$(\HH^3\cup\Omega(\Gamma_*))/\Gamma_*$? Can a dynamical
construction select its hyperbolic metric or a preferred geometric
map? The equality of boundary surface types in
\eqref{eq:qgeo-puncttorus} and \eqref{eq:qgeo-cusp-boundary}
\emph{does not} settle this question.
\end{question}
This parabolic rank-one cusp problem is distinct from the simply
degenerate, filling-ending-lamination problem of
Theorem~\ref{thm:ray-bers-end}. The two should not be conflated.
We construct an example as an answer on the question above in the next section

\subsection{The regular grand-orbit three-manifold for $1/8\le t\le1/4$}
\label{sec:qgeo-postcritical-kleinian}
In this section the parameter range is \emph{only}
$I=[1/8,1/4]$.  In contrast to the transverse collapse, which
identifies complete leaves of the \emph{side boundary} of $B_I$,
we now take grand orbits of the \emph{fibered dynamics} in the
interior.  The quotient map $q_I:B_I\to\widehat B_I$ of
Theorem~\ref{thm:qgeo-collapse} identifies no interior points;
its restriction to the interiors is a homeomorphism.
The dynamical compatibility $q_I\circ F=\widehat F_I\circ q_I$
therefore transports the \emph{same} regular orbit equivalence
between these interiors.

Write $\operatorname{PC}(F)$ for the relative, fiberwise closed
postcritical set and set
\[
 \mathcal P_I=\operatorname{GO}_{F}(\operatorname{PC}(F))
             \cap\operatorname{Int}B_I,\qquad
 V_I=\operatorname{Int}B_I\setminus\mathcal P_I.
\]
The saturation is necessary: deleting only the forward
postcritical orbit is not sufficient for a quotient by grand orbits.
Where required for a regular surface quotient, the attracting fixed
point's grand orbit is included in the deleted set (it belongs to
its fiberwise postcritical closure).  We take the grand-orbit
relation only on $V_I$ and write
\[
 \mathcal M_I=V_I/\!\sim_{\mathrm{GO}}.
\]
As in the preceding regular-attracting construction, it is useful
to use the union of the \emph{regular attracting components} of
$V_I$; no claim is made here that quotienting every component of
the set-theoretic interior of a filled-Julia ball yields one
connected three-manifold without further argument.

\begin{proposition}[Transport through the transverse collapse]
\label{prop:qgeo-transport-orbits}
The transverse collapse transports the postcritical saturation of
the interior dynamics equivariantly. Then the restriction of
$q_I$ induces a homeomorphism between their corresponding regular
grand-orbit quotient spaces, whenever either is endowed with its
quotient topology.
\end{proposition}
\begin{proof}
The transverse equivalence classes meeting $\operatorname{Int}B_I$
are singletons.  Hence $q_I$ restricts to a homeomorphism of
interiors.  Since $q_I\circ F=\widehat F_I\circ q_I$, two points
have intersecting forward orbits if and only if their images do.
Equivariance transports the deleted saturated sets and makes the
restriction an equivariant homeomorphism of regular domains.
The universal property of quotient topologies gives the required
homeomorphism.
\end{proof}

For $1/8\le t<1/4$, the regular attracting grand-orbit quotient
$S_t$ of \eqref{eq:qgeo-quotient} is a once-punctured torus.  Over
the half-open interval the established marked surface-bundle
construction gives
\begin{equation}\label{eq:qgeo-fixed-orbit-product}
 \mathcal M_I^{\rm att}\cong
 S_{1,1}\times[1/8,1/4),
 \qquad
 \operatorname{Int}\mathcal M_I^{\rm att}
 \cong S_{1,1}\times(1/8,1/4).
\end{equation}
In particular, its open three-manifold interior has the same
abstract topological type as $\HH^3/\Gamma_*$ for a
\emph{marked, discrete, torsion-free punctured-torus group}
$\Gamma_*$ with the corresponding cusp.  The fixed Bers-slice
pinching limit of \eqref{eq:qgeo-cusp-boundary} provides a
candidate group.  Choosing a marking-preserving homeomorphism
transports its complete hyperbolic metric to the open orbit
three-manifold; provided the restricted grand-orbit projection is
an unbranched covering, this metric can then be lifted to the
regular domain by pullback.

The preceding construction gives an \emph{abstract pulled-back}
hyperbolic structure, not yet a canonically dynamically selected
isometry or an extension of the map $F$ to hyperbolic space.
Moreover the parabolic endpoint $t=1/4$ belongs to a
\emph{boundary completion}: the normalized nodal limit is
$S_{0,3}$, while the interior fibers remain of type $S_{1,1}$.
Compatibility of the completion with the marked conformal boundary
of $(\HH^3\cup\Omega(\Gamma_*))/\Gamma_*$, and the covering
property of the full regular projection, require independent proof.

\begin{remark}[Quasi-Fuchsian interpretation of the regular interval]
\label{rem:qgeo-qf-interval}
For the \emph{fixed interval} $I=[1/8,1/4]$ the regular
three-dimensional grand-orbit construction admits a particularly
transparent Bers-slice interpretation.  Its interior, for
$1/8<t<1/4$, has the marked topological type
$S_{1,1}\times\mathbb R$.  Given two marked conformal structures
$X,Y\in\mathcal T(S_{1,1})$, Bers' simultaneous uniformization
produces a quasi-Fuchsian punctured-torus group $\Gamma(X,Y)$ with
\[
 \HH^3/\Gamma(X,Y)\cong S_{1,1}\times\mathbb R,
 \qquad
 \Omega(\Gamma(X,Y))/\Gamma(X,Y)\cong X\sqcup Y.
\]
Fixing $X$ places these groups in one Bers slice.  Thus the
\emph{abstract} regular orbit manifold can be equipped with the
complete hyperbolic metric of a quasi-Fuchsian group; if its regular
orbit projection is an unbranched covering, the metric also lifts to
the corresponding regular domain in $B_I$.

At the upper cap $t=1/4$, pinching a specified nonseparating curve
in the variable conformal factor gives a \emph{candidate} geometrically
finite Bers-boundary cusp group $\Gamma_*$ whose conformal boundary
has a once-punctured torus component and a thrice-punctured sphere
component (the latter is the normalization of the nodal pinching
limit).  The lower cap $t=1/8$ belongs to the attracting regime.
Neither the choice of $X,Y$ from the dynamical data, nor an
identification of the dynamical caps with these conformal boundary
components, is automatic.  A marking-compatible extension across the
parabolic cap and the covering property remain the explicit
geometric tasks of this example; the topology alone does not supply
a canonical Kleinian realization \cite{BersSim,MinskyPT}.
\end{remark}

\begin{remark}[Scope of this example]
Only the family $f_t(z)=z^2+t$ for $1/8\le t\le1/4$ is treated in
this three-dimensional orbit-space example.  Extensions to other
hyperbolic components, their parabolic boundaries, and
superattracting parameters (including non-Hausdorff grand-orbit
quotients and limits of projective measured laminations) will be
considered in a subsequent paper.
\end{remark}

\subsection{General rays: external-angle pinching is not an ending lamination}
For a ray $\gamma\subset\mathcal H_0$ tending to a boundary
parameter $c_*$, the limit Julia set need not be a Jordan curve.
If $J(f_{c_*})$ is locally connected, its external-angle landing
map $h_*:S^1\to J(f_{c_*})$ is continuous and onto, but in general
noninjective. The equivalence relation
\begin{equation}\label{eq:qgeo-angles}
 \zeta\approx_*\zeta'
 \quad\Longleftrightarrow\quad h_*(\zeta)=h_*(\zeta')
\end{equation}
is forward invariant under $\zeta\mapsto\zeta^2$.
Its convex-hull chords provide the usual \emph{dynamical angle
lamination} description when the relevant lamination hypotheses
hold. Such identifications at $c_*$ must be distinguished from
(1) collapse of the transverse Julia annulus and
(2) pinching of closed curves in a Kleinian surface group.
No equality with a hyperbolic three-manifold's \emph{ending
lamination} follows from local connectivity, an irrational
multiplier, or the angle relation \eqref{eq:qgeo-angles} alone.

The preceding propositions give a corrected version of the two
constructions in these notes. They leave the separate task of a marked \emph{geometric} realization
of the orbit bundle in the specified Bers-cusp three-manifold.
These tasks are independent of the filling-lamination construction
of Section~\ref{sec:ray-cannon-thurston}.

\subsection{Collapsing the Julia annulus: an explicit three-ball quotient}
The \emph{second} construction does not delete the critical orbit.
Collapse each complete transverse leaf $L_\zeta$ of the
Julia annulus to one point, leaving interior points of the two caps
and of the other fibers unchanged. Denote this equivalence by
$\sim_{\mathcal L}$ and write
$q_I:B_I\to B_I/\!\sim_{\mathcal L}$ for its quotient map.

\begin{theorem}[The transverse-foliation quotient]
\label{thm:qgeo-collapse}
The quotient $\widehat B_I=B_I/\!\sim_{\mathcal L}$ is a closed
three-ball. Under the disk trivialization $\Psi$ it is given
explicitly by the quotient map
\begin{equation}\label{eq:qgeo-Q}
 Q:[0,1]\times\overline\DD\to\overline{\mathbb B^3},
 \quad
 Q(s,z)=\bigl((2s-1)\sqrt{1-|z|^2},\,z\bigr).
\end{equation}
The fibered map $F$ descends to a continuous surjection
$\widehat F_I:\widehat B_I\to\widehat B_I$ satisfying
$\widehat F_I q_I=q_I F$. On the equatorial circle its action is
doubling. On the two cap disks it is conjugate respectively to
$f_{1/8}|K_{1/8}$ and $f_{1/4}|K_{1/4}$.
\end{theorem}
\begin{proof}
The map $Q$ is continuous and onto the stated ball. If $|z|<1$,
then $s$ is recovered uniquely from the first coordinate, while for
$|z|=1$ all $s\in[0,1]$ have the same image $(0,z)$. These are
exactly the prescribed equivalence classes. The quotient of a
compact space by this map is homeomorphic to the Hausdorff ball.
The compatibility $F(L_\zeta)=L_{\zeta^2}$ from the external-angle marking implies that $F$ respects the
equivalence classes, so it descends uniquely and continuously. The
map is onto since each $f_t:K_t\to K_t$ is onto. The statements
about the equator and caps follow from the definitions.
\end{proof}

\begin{figure}[H]\centering
\begin{tikzpicture}[>=Stealth,scale=.88]
 \fill[blue!5] (-1.3,0) rectangle (1.3,2.55);
 \draw[blue!55!black,thick] (-1.3,0)--(-1.3,2.55) (1.3,0)--(1.3,2.55);
 \draw[blue!55!black,thick,fill=blue!13] (0,0) ellipse (1.3 and .26);
 \draw[blue!55!black,thick,fill=blue!13] (0,2.55) ellipse (1.3 and .26);
 % Leaves lie on the side annulus; no leaves are drawn through its interior.
 \foreach \a in {195,220,245,270,295,320,345}{
   \draw[orange!80!black,thick]
     ({1.3*cos(\a)},{.26*sin(\a)})--
     ({1.3*cos(\a)},{2.55+.26*sin(\a)});}
 \node[below] at (0,-.35) {$I\times\overline\DD$};
 \draw[->,thick] (1.75,1.27)--(3.08,1.27);
 \node[above] at (2.42,1.27) {$q_I$};
 \filldraw[draw=blue!55!black,fill=blue!8,thick] (4.75,1.28) circle (1.25);
 \draw[orange!80!black,very thick,dashed] (3.5,1.28) arc (180:0:1.25 and .3);
 \draw[orange!80!black,very thick] (3.5,1.28) arc (180:360:1.25 and .3);
 \node[above] at (4.75,2.67) {upper cap};
 \node[below] at (4.75,-.18) {lower cap};
 \node[below=11pt] at (4.75,-.6) {$\widehat B_I\cong\overline{\mathbb B^3}$};
\end{tikzpicture}
\caption{Collapse of the \emph{side annulus} to the \emph{equator}
by the explicit map \eqref{eq:qgeo-Q}. The vertical lines depict
transverse leaves, not dynamical orbits.}\label{fig:qgeo-ball}
\end{figure}
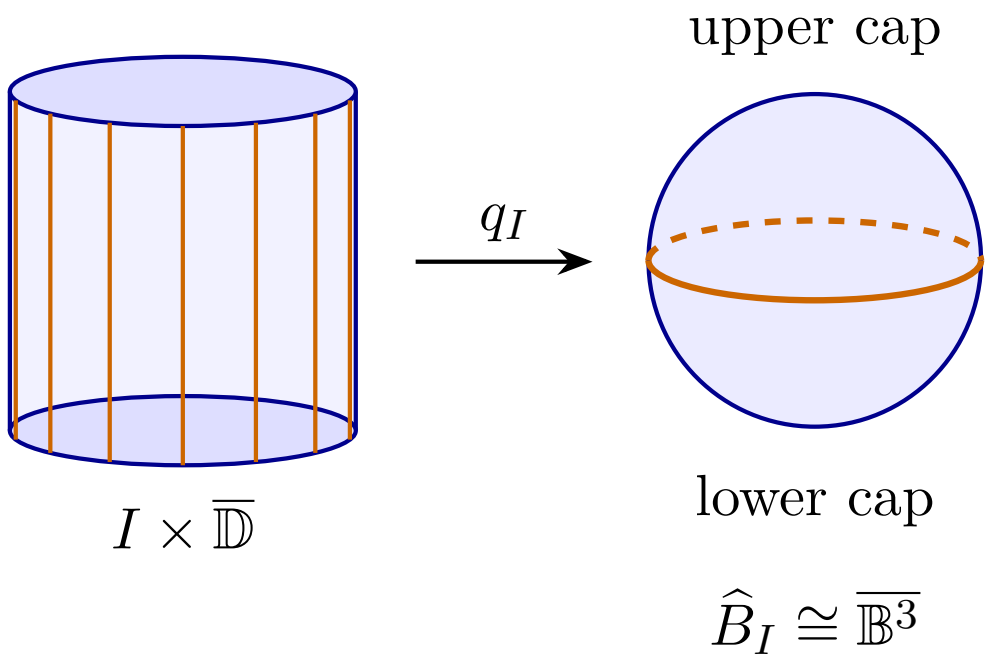

\begin{lemma}[Inverse collars along the Julia annulus]
\label{def:qgeo-collars}
For the chosen quadratic family $I=[1/8,1/4]$, every complete
transverse boundary leaf $L_\zeta$ admits a saturated relative
collar $W$ disjoint from the critical-value arc. Its preimage has
two disjoint saturated inverse-branch collars, each mapped
homeomorphically onto $W$. Their images in the leaf quotient are
open neighborhoods.
\end{lemma}
\begin{proof}
The critical point $0$ and its value $t$ lie in the interior
attracting Fatou disk for every $t\in I$, and are disjoint from
the compact Julia annulus. The family map is therefore a local
homeomorphism near the Julia annulus. The restriction to the annulus
is the product family of doubling maps under the boundary marking.
Choose a sufficiently small angular arc about $\zeta$ and two
disjoint inverse arcs. Compactness of the complete boundary leaf,
local inverse branches, and the disk trivialization provide compatible
small transverse collars, after shrinking them uniformly along the
leaf. The quotient map is a homeomorphism in the interior and maps
the saturated collars to open neighborhoods of the corresponding
equatorial point.
\end{proof}

\begin{proposition}[The branched three-ball map]
\label{prop:qgeo-conditional-branch}
The induced map $\widehat F_I:\widehat B_I\to\widehat B_I$ of
Theorem~\ref{thm:qgeo-collapse} is a degree-two topological branched
covering. Its branch set is the image of $I\times\{0\}$; the
equator is disjoint from the branch set.
\end{proposition}
\begin{proof}
Off the equator, the quotient is locally a homeomorphism and the
fibered map has the standard quadratic branch model at $z=0$ and
local degree one elsewhere. At the equator the inverse-collar lemma
provides two disjoint local inverse sheets. The total fiber degree
is two and no interior points in a disk fiber are identified by the
transverse collapse. Hence there are no further branch points.
\end{proof}

\subsection{Boundary gluing for the two prescribed caps}
The boundary of $\widehat B_I$ consists of the
$f_{1/8}$-cap and the $f_{1/4}$-cap glued along their marked
external-angle circles.  The induced map has the prescribed
fiberwise dynamics on both caps and doubles external angles on their
common seam.  The map on the lower cap is now $f_{1/8}$, \emph{not}
$z\mapsto z^2$.  In particular, the boundary conjugacy to the
rational map $f_{1/4}$ available when the lower cap is the
superattracting $t=0$ disk is not asserted for the present interval.
The two-cap gluing is a topological construction; neither a rational
mating realization nor compatibility with a three-dimensional
Poincar\'e extension follows from it.

\paragraph{Conclusion: polynomial boundary dynamics and three-dimensional extensions.}
Our geometric constructions also have concrete polynomial models,
starting already in degree two.  In the quadratic cardioid--cusp
family $f_c(z)=z^2+c$ of the previous section, for the fixed interval $I=[1/8,1/4]$, the
external-angle foliation quotient is a topological closed
three-ball.  Its boundary is assembled by a topological mating,
and the quadratic Julia set $J(f_{1/4})$ occurs as a distinguished
subset of the boundary sphere in that construction.  This is a
\emph{topological} boundary realization; the construction by itself
does not make the quotient ball isometric to $\mathbb H^3$ and does
not provide a canonical single-valued hyperbolic self-map of the
ball whose full boundary dynamics is $f_{1/4}$.

A complementary, more general result is known independently:
Cabrera--Makienko--Sienra \cite{CMS} construct Poincar\'e-type
extensions of rational maps via hyperbolic-space maps, in
particular providing extension models for polynomial maps of
degree at least two.  Under the usual closed-ball compactification
$\overline{\mathbb H^3}=\mathbb H^3\cup\widehat{\mathbb C}$,
any extension with boundary restriction $P$ carries the Julia
set $J(P)$ on the ideal boundary, where it is the Julia set of
\emph{the boundary map} $P$.  This does not assert that $J(P)$
is the entire ideal boundary, nor does it identify $J(P)$ with a
three-dimensional Julia set of the interior extension.  Nor does
an arbitrary such Poincar\'e-type extension automatically descend
to the specifically prescribed simply degenerate manifold
$\mathbb H^3/\Gamma_\infty$.

Consequently, quadratic examples already demonstrate a boundary
realization of polynomial Julia dynamics, and the general
Poincar\'e-extension theory reaches higher degrees.  The new
problem specific to Kleinization is to relate such boundary
extensions to the \emph{dynamically marked} grand-orbit surface
bundle, and to determine when its Riemannian realization can be
compared with a Kleinian end whose ending lamination is identified
independently.  The existence of the two constructions does not
by itself establish that identification.

\section{Open analytic problems}\label{sec:geometry-synthesis}
The results above isolate three nonformal steps needed for a geometric
Kleinization theorem beyond the current conditional statements.
\begin{enumerate}
\item \emph{Geodesic realization:} determine the image of the
classifying map $\eta:B\to\Teich(S)$ for a given critically marked
stable family, and prove existence of a coherent lift of a
prescribed infinite geodesic ray when appropriate.
\item \emph{Bers limits:} for a realized ray, establish algebraic
convergence, rule out accidental parabolics when necessary, and
identify the ending invariant without presupposing it.
\item \emph{Postcritical orbit-space realization in the fixed example:} prove
the claimed covering property and construct the marking-compatible
parabolic completion of the regular orbit bundle over
$1/8\le t\le1/4$, with its cusp structure and conformal
boundary as in Section~\ref{sec:qgeo-postcritical-kleinian}.
\end{enumerate}
These questions are logically distinct. The first concerns dynamic
parameter realizability, the second concerns Kleinian degeneration,
and the third concerns the regular orbit-space covering and its
possible Kleinian completion.
The corresponding general case is reserved for a subsequent paper.


\begin{thebibliography}{99}
\bibitem{AstorgTeich} M. Astorg, \emph{The Teichmuller space of a rational map immerses into moduli space}, Advances in Mathematics \textbf{313} (2017), 991--1023. \url{https://doi.org/10.1016/j.aim.2017.04.013}.
\bibitem{AvilaBuffCheritat} A. Avila, X. Buff, and A. Ch\'eritat, \emph{Siegel disks with smooth boundaries}, Acta Mathematica \textbf{193} (2004), 1--30.
\bibitem{AvilaBuffCheritatEverywhere} A. Avila, X. Buff, and A. Ch\'eritat, \emph{Smooth Siegel disks everywhere}, \url{https://arxiv.org/abs/1911.10056}.
\bibitem{Bers} L. Bers, \emph{Fiber spaces over Teichmuller spaces}, Acta Mathematica 130 (1973), 89--126. \url{https://doi.org/10.1007/BF02392263}.
\bibitem{BersSim} L. Bers, \emph{Simultaneous uniformization}, Bulletin of the American Mathematical Society \textbf{66} (1960), 94--97. \url{https://doi.org/10.1090/S0002-9904-1960-10417-X}.
\bibitem{BonahonCurrents} F. Bonahon, \emph{The geometry of Teichm\"uller space via geodesic currents}, Inventiones Mathematicae \textbf{92} (1988), no.~1, 139--162. \url{https://doi.org/10.1007/BF01393996}.
\bibitem{BCM} J. F. Brock, R. D. Canary, and Y. N. Minsky, \emph{The classification of Kleinian surface groups, II: The Ending Lamination Conjecture}, Annals of Mathematics \textbf{176} (2012), 1--149. \url{https://doi.org/10.4007/annals.2012.176.1.1}.
\bibitem{BuffCheritatAnnals} X. Buff and A. Ch\'eritat, \emph{The Brjuno function continuously estimates the size of quadratic Siegel disks}, Annals of Mathematics (2) \textbf{164} (2006), 265--312. \url{https://doi.org/10.4007/annals.2006.164.265}.
\bibitem{BuffCheritatYoccoz} X. Buff and A. Ch\'eritat, \emph{A new proof of a conjecture of Yoccoz}, Annales de l'Institut Fourier \textbf{61} (2011), no.~1, 319--350. \url{https://doi.org/10.5802/aif.2603}.
\bibitem{CMS} C. Cabrera, P. Makienko and G. Sienra, \emph{On Poincar\'e extensions of rational maps}, Conformal Geometry and Dynamics \textbf{19} (2015), 197--220. \url{https://doi.org/10.1090/ecgd/281}.
\bibitem{DasMj} S. Das and Mahan Mj, \emph{Addendum to Ending Laminations and Cannon--Thurston Maps: Parabolics}, preprint/appendix. \url{https://arxiv.org/abs/1002.2090}.
\bibitem{DeMarco} L. DeMarco, \emph{Dynamics of rational maps: a current on the bifurcation locus}, Mathematical Research Letters 8 (2001), 57--66. \url{https://doi.org/10.4310/MRL.2001.v8.n1.a7}.
\bibitem{Douady} A. Douady, \emph{Does a Julia set depend continuously on the polynomial?}, in Complex Dynamical Systems, Proc. Sympos. Appl. Math. 49, American Mathematical Society, 1994, pp. 91--138.
\bibitem{FS} J. E. Forn\ae ss and N. Sibony, \emph{Closing lemma for holomorphic functions in $\CC$}, Ergodic Theory and Dynamical Systems 18 (1998), 153--170. \url{https://doi.org/10.1017/S0143385798097533}.
\bibitem{GuoGuptaHuang} R. Guo, S. Gupta, and Z. Huang,
\emph{Curvatures on the Teichm\"uller curve}, Indiana University
Mathematics Journal \textbf{60} (2011).
\url{https://doi.org/10.1512/iumj.2011.60.4443};
\url{https://arxiv.org/abs/1005.2356}.
\bibitem{Jaksztas} L. Jaksztas, \emph{On the continuity of the Hausdorff dimension of the Julia--Lavaurs sets}, Fundamenta Mathematicae 214 (2011), 119--133. \url{https://doi.org/10.4064/fm214-2-2}. The quadratic transit statement used here is Proposition 2.3.
\bibitem{JonssonSkew} M. Jonsson, \emph{Dynamics of polynomial skew products on $\CC^2$}, Mathematische Annalen \textbf{314} (1999), no.~3, 403--447. \url{https://doi.org/10.1007/s002080050301}. In particular, Proposition~3.2 and Corollary~6.5; the moving-base setting differs from the present fixed-base family.
\bibitem{JonssonFiber} M. Jonsson, \emph{Ergodic properties of fibered rational maps}, Arkiv f\"or Matematik \textbf{38} (2000), no.~2, 281--317. \url{https://doi.org/10.1007/BF02384321}. In particular, Theorem~2.1, Proposition~2.4, Theorem~3.1, and Section~6.
\bibitem{ManeHerman} R. Ma\~n\'e, \emph{On the instability of Herman rings}, Inventiones Mathematicae 81 (1985), 459--471. \url{https://doi.org/10.1007/BF01388582}.
\bibitem{McMullenConvergence} C. T. McMullen,
\emph{Hausdorff dimension and conformal dynamics II: Geometrically
finite rational maps}, Commentarii Mathematici Helvetici
\textbf{75} (2000), 535--593.
\url{https://ems.press/journals/cmh/articles/307}.
Horocyclic convergence and Hausdorff limits in the presence
of parabolic cycles.
\bibitem{MS} C. T. McMullen and D. P. Sullivan, \emph{Quasiconformal Homeomorphisms and Dynamics III. The Teichmuller Space of a Holomorphic Dynamical System}, Advances in Mathematics 135 (1998), 351--395. \url{https://doi.org/10.1006/aima.1998.1726}. Background for the dynamical deformation-space programme.
\bibitem{Milnor} J. Milnor, \emph{Dynamics in One Complex Variable}, third edition, Annals of Mathematics Studies 160, Princeton University Press, 2006.
\bibitem{MilnorLattes} J. Milnor, \emph{On Latt\`es maps}, in
\emph{Dynamics on the Riemann Sphere: A Bodil Branner Festschrift},
European Mathematical Society, 2006, pp.~9--43.
\url{https://people.math.harvard.edu/~demarco/Math295/Milnor_Lattes.pdf}.
\bibitem{MinskyBG} Y. N. Minsky, \emph{Bounded geometry for Kleinian groups}, Inventiones Mathematicae \textbf{146} (2001), 143--192. \url{https://arxiv.org/abs/math/0105078}.
\bibitem{MinskyPT} Y. N. Minsky, \emph{The classification of punctured-torus groups}, Annals of Mathematics (2) \textbf{149} (1999), no.~2, 559--626. \url{https://doi.org/10.2307/120976}.
\bibitem{MjCT} Mahan Mj, \emph{Cannon--Thurston maps for surface groups}, Annals of Mathematics \textbf{179} (2014), 1--80. \url{https://doi.org/10.4007/annals.2014.179.1.1}.
\bibitem{MjEL} Mahan Mj, \emph{Ending laminations and Cannon--Thurston maps}, Geometric and Functional Analysis \textbf{24} (2014), 297--321. \url{https://arxiv.org/abs/math/0701725}.
\bibitem{Mosher} L. Mosher, \emph{Stable Teichm\"uller quasigeodesics and ending laminations}, Geometry \& Topology 7 (2003), 33--90. \url{https://arxiv.org/abs/math/0107035}.
\bibitem{Ohshika} K. Ohshika, \emph{Reduced Bers boundaries of Teichm\"uller spaces}, Annales de l'Institut Fourier \textbf{64} (2014), 145--176. \url{https://doi.org/10.5802/aif.2842}.
\bibitem{Rees} M. Rees, \emph{Positive measure sets of ergodic rational maps}, Annales scientifiques de l'\'Ecole Normale Sup\'erieure (4) 19 (1986), 383--407. \url{https://doi.org/10.24033/asens.1511}.
\bibitem{Shen} Y. Shen, \emph{Isomorphisms of fiber spaces over Teichmuller spaces}, exposition, Sections 1--2. \url{https://www.mathsoc.jp/section/complex/PDF/2005_2.pdf}.
\bibitem{ThurstonFiber} W. P. Thurston, \emph{Hyperbolic structures on 3-manifolds, II: surface groups and 3-manifolds which fiber over the circle}, 1986 preprint, revised 1998. \url{https://arxiv.org/abs/math/9801045}. Theorem 0.1 and Sections 2, 5.
\end{thebibliography}
\end{document}